\documentclass[11pt]{article}
\usepackage[margin=1.1in]{geometry}
\usepackage{amsmath,amssymb,amsthm,booktabs,microtype,tabularx}
\usepackage{tikz,float}
\usetikzlibrary{arrows.meta}
\usepackage[hidelinks]{hyperref}
\hypersetup{pdftitle={The maximum size of a Sidon set in F2\string^11}}

\newtheorem{theorem}{Theorem}[section]
\newtheorem{lemma}[theorem]{Lemma}
\newtheorem{proposition}[theorem]{Proposition}
\newtheorem{corollary}[theorem]{Corollary}
\theoremstyle{definition}
\newtheorem{definition}[theorem]{Definition}
\theoremstyle{remark}
\newtheorem{remark}[theorem]{Remark}

\newcommand{\F}{\mathbb F_2}

\DeclareUrlCommand\file{\urlstyle{tt}}
\newcommand{\Lmax}[1]{L_{\max}(#1)}
\newcommand{\eps}[1]{\epsilon(#1)}
\newcommand{\pc}[2]{\left\lceil #1\right\rceil_{#2}}
\newcommand{\comp}[1]{\hyperref[comp:#1]{\ref*{comp:#1}}}
\makeatletter
\newcommand{\complabel}[2]{\phantomsection\begingroup\def\@currentlabel{#2}\label{comp:#1}\endgroup}
\makeatother

\floatstyle{ruled}
\newfloat{algorithm}{htbp}{loa}
\floatname{algorithm}{Algorithm}
\floatstyle{plain}
\newcounter{stepno}
\newcounter{depthalgo}
\newenvironment{algorithmic}[1][1]{%
  \small\setcounter{depthalgo}{0}%
  \begin{list}{\footnotesize\arabic{stepno}.}{%
    \usecounter{stepno}\setlength{\leftmargin}{2.6em}%
    \setlength{\labelwidth}{2em}\setlength{\labelsep}{.6em}%
    \setlength{\itemsep}{1pt}\setlength{\parsep}{0pt}\setlength{\topsep}{3pt}}%
  }{\end{list}}
\newcommand{\Require}{\item[\textbf{Input}]}
\newcommand{\Ensure}{\item[\textbf{Output}]}
\newcommand{\State}{\item\hspace*{\dimexpr1.4em*\value{depthalgo}\relax}\ignorespaces}
\newcommand{\Return}{\textbf{return}\space}
\newcommand{\If}[1]{\State\textbf{if} #1 \textbf{then}\stepcounter{depthalgo}}
\newcommand{\For}[1]{\State\textbf{for} #1 \textbf{do}\stepcounter{depthalgo}}
\newcommand{\Else}{\addtocounter{depthalgo}{-1}\State\textbf{else}\stepcounter{depthalgo}}
\newcommand{\EndIf}{\addtocounter{depthalgo}{-1}\State\textbf{end if}}
\newcommand{\EndFor}{\addtocounter{depthalgo}{-1}\State\textbf{end for}}

\title{The maximum size of a Sidon set in \texorpdfstring{$\mathbb F_2^{11}$}{F2\string^11}}
\author{Vladislav Grauman\footnote{Email: vladislav.grauman@math.msu.ru}}
\date{}

\begin{document}
\maketitle

\begin{abstract}
We prove that the maximum size of a Sidon set in $\F^{11}$ is $48$, improving the previous upper bound of $58$. Our upper bound is equivalent to the nonexistence of a binary linear $[48,37,5]$ code. Starting from a hypothetical $49$-point Sidon set, we choose a largest hyperplane section and repeat within each chosen section. At each step, the Walsh coefficients of the chosen section bound the corresponding coefficients of the block in the other coset. Together with the second and fourth Walsh moments, these bounds restrict the possible section sizes. We exclude the remaining cases by moment inequalities, an exact linear programming certificate and exhaustive searches. The accompanying programs reproduce the searches and verify the affine maps and exclusion certificates. We deduce that the maximum linearity among almost perfect nonlinear maps from $\F^6$ to itself is $32$. Finally, we use a quadratic form derived from the Walsh spectrum to bound the size of a Sidon set in $\F^{12}$ by $82$.
\end{abstract}



\section{Introduction}

A Sidon set in $\F^d$ is a set in which each sum of two distinct points determines the unordered pair uniquely. The terminology comes from the study of Sidon sets in groups~\cite{babai-sos}. Over $\F$, a repeated pair sum is equivalent to a zero sum of four distinct points. This is the affine-geometric condition that no four points lie in a two-flat. These sets are also called caps in $\mathrm{AG}(d,2)$, $2$-caps, or quad-free sets~\cite{bennett,quad128}. Let $s(d)$ be their maximum size. Counting pair sums gives $\binom{s(d)}2\le 2^d-1$, which allows up to $64$ points in dimension eleven. Dimension eleven is the first dimension for which the table of Czerwinski and Pott~\cite[Table~2]{cp-large} leaves the maximum open.

Bounds on $s(d)$ have consequences for binary double-error-correcting codes. Consider a binary linear code of redundancy $d$ and minimum distance at least five. Adjoining zero to the columns of a full-rank parity-check matrix gives a Sidon set in $\F^d$. Conversely, from a Sidon set of size $n+1$ that affinely spans $\F^d$, we obtain such a code of length $n$ by translating one point to zero and using the other $n$ points as parity-check columns~\cite{cp-codes,cp-large}. Thus a $49$-point Sidon set in dimension eleven would correspond to a code of length $48$ and dimension $37$.

A second application comes from almost perfect nonlinear (APN) maps. Their graphs are Sidon sets, and a large Walsh coefficient gives a large hyperplane section of the graph~\cite{cp-large}. For an APN map on six variables, the graph lies in dimension twelve and each of its hyperplane sections lies in dimension eleven. Our bound on these sections determines the largest possible linearity. Section~\ref{sec:apn} gives the conventions for linearity and nonlinearity.

Table~\ref{tab:sidon-values} compares the bounds of Czerwinski and Pott with ours. We also obtain a bound in dimension twelve by applying the dimension-eleven result to every hyperplane section of a putative $83$-point set.

\begin{table}[htbp]
\centering
\caption{Bounds on $s(d)$ in nearby dimensions. The first row is from Czerwinski and Pott~\cite[Table~2]{cp-large}. The lower bound $86$ in dimension thirteen follows by adjoining zero to the parity-check columns of the code of Grauman and Sobolev~\cite[Theorem~9]{grauman-sobolev}.}\label{tab:sidon-values}
\begin{tabular}{@{}lrrrrrrr@{}}
\toprule
$d$ & $7$ & $8$ & $9$ & $10$ & $11$ & $12$ & $13$\\
\midrule
Previously tabulated & $12$ & $18$ & $24$ & $34$ & $[48,58]$ & $[66,89]$ & $[82,125]$\\
Updated bounds & $12$ & $18$ & $24$ & $34$ & $48$ & $[66,82]$ & $[86,125]$\\
\bottomrule
\end{tabular}
\end{table}

\begin{theorem}\label{thm:main}
There is no $49$-point Sidon set in $\F^{11}$. Equivalently, neither a binary linear $[48,37,5]$ code nor a binary linear $[49,37,6]$ code exists.
\end{theorem}

Adjoining zero to the parity-check columns of Chen's binary linear $[47,36,5]$ code~\cite{chen,grassl} gives a matching construction of size $48$. Appendix~\ref{app:witness} gives the coordinates.

\begin{corollary}\label{cor:s11}
We have $s(11)=48$, and the maximum length at redundancy $11$ and minimum distance at least five is $47$.
\end{corollary}

\begin{corollary}\label{cor:codes}
If $d_2(n,k)$ denotes the largest minimum distance of a binary linear $[n,k]$ code, then $d_2(48,37)=4$ and $d_2(49,37)=5$.
\end{corollary}

\begin{corollary}\label{cor:apn}
Every APN map $F\colon\F^6\to\F^6$ has linearity $L(F)\le32$, or equivalently nonlinearity $\operatorname{NL}(F)\ge16$. Equality is attained.
\end{corollary}

\begin{corollary}\label{cor:dim12}
The maximum size of a Sidon set in dimension twelve satisfies $66\le s(12)\le82$.
\end{corollary}

Grassl's tables~\cite{grassl} give the intervals $[4,5]$ at $(n,k)=(48,37)$ and $[5,6]$ at $(49,37)$. Corollary~\ref{cor:codes} settles both entries. Corollary~\ref{cor:dim12} also determines $d_2(n,n-12)$ for $82\le n\le88$.

At redundancy $13$, the binary linear $[85,72,5]$ code of Grauman and Sobolev~\cite[Theorem~9]{grauman-sobolev} is optimal with respect to minimum distance. In particular, $d_2(85,72)=5$ by Proposition~\ref{prop:long-codes}.

\subsection{Overview of the proof}

Start with a hypothetical $49$-point Sidon set. Choose a hyperplane containing as many of its points as possible, then repeat inside the chosen hyperplane until reaching dimension seven. Walsh moments bound the size of each section from below. Known results in the smaller dimensions bound it from above.

The advantage of choosing a largest section is that it also restricts the points outside it. In suitable coordinates, write one step of the construction as
\[
 S=(A\times\{0\})\cup(B\times\{1\}),
\]
where $A$ is a largest hyperplane section. The Sidon property forces the pair sums of $A$ and $B$ to be disjoint. In addition, for each nonzero linear functional $u$ on the hyperplane, the Walsh coefficients satisfy
\[
 |W_A(u)|+|W_B(u)|\le |A|-|B|.
\]
Indeed, the two extensions of $u$ to the ambient space give the sum and the difference of these coefficients. Thus a large imbalance in $A$ forces the corresponding split of $B$ to be nearly even. This observation restricts the successive section sizes and later allows us to discard many partial extensions.

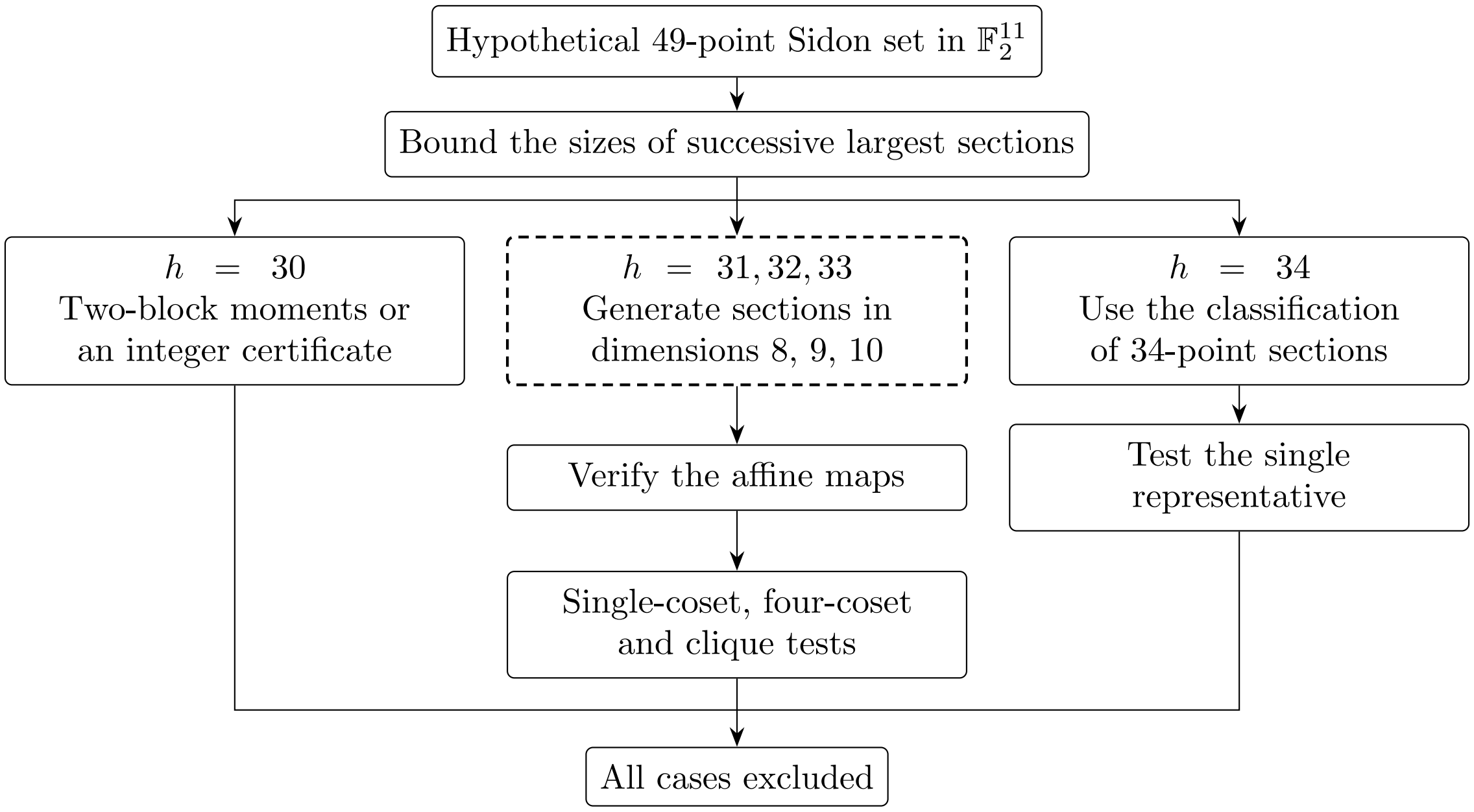
\begin{figure}[htbp]
\centering
\begin{tikzpicture}[
  x=.32\linewidth, y=1cm,
  nodebox/.style={draw, rounded corners=2pt, align=center, font=\small,
    inner xsep=4pt, inner ysep=5pt},
  branch/.style={nodebox, text width=.275\linewidth},
  needsgen/.style={branch, densely dashed, thick},
  flow/.style={-{Stealth[length=2mm]}}
]
\node[nodebox] (start) at (0,0) {Hypothetical $49$-point Sidon set in $\F^{11}$};
\node[nodebox] (reduction) at (0,-1.05) {Bound the sizes of successive largest sections};
\node[branch] (small) at (-1,-2.75) {$h=30$\\Two-block moments or an integer certificate};
\node[needsgen] (middle) at (0,-2.75) {$h=31,32,33$\\Generate sections in dimensions $8$, $9$, $10$};
\node[branch] (large) at (1,-2.75) {$h=34$\\Use the classification of $34$-point sections};
\node[branch] (cover) at (0,-4.45) {Verify the affine maps};
\node[branch] (terminal) at (0,-5.95) {Single-coset, four-coset\\and clique tests};
\node[branch] (clique) at (1,-4.45) {Test the single representative};
\node[nodebox] (end) at (0,-7.50) {All cases excluded};
\coordinate (split) at (0,-1.62);
\coordinate (merge) at (0,-6.82);
\draw[flow] (start) -- (reduction);
\draw (reduction) -- (split);
\draw[flow] (split) -| (small.north);
\draw[flow] (split) -- (middle.north);
\draw[flow] (split) -| (large.north);
\draw[flow] (middle) -- (cover);
\draw[flow] (cover) -- (terminal);
\draw[flow] (large) -- (clique);
\draw (small.south) |- (merge);
\draw (clique.south) |- (merge);
\draw (terminal) -- (merge);
\draw[flow] (merge) -- (end);
\end{tikzpicture}
\caption{Proof by the size $h$ of a largest ten-dimensional section. The dashed box marks the exhaustive generation on which completeness of the section lists depends.}\label{fig:roadmap}
\end{figure}

Let $h$ be the size of a largest hyperplane section of the original set, and let $b$ be the size of a largest hyperplane section within that chosen section. We show that $30\le h\le34$. Figure~\ref{fig:roadmap} groups the cases by $h$, and Table~\ref{tab:cases} refines them by $b$. Theorem~\ref{thm:reduction} justifies this division into cases. At $h=30$ the Walsh restrictions are strong enough to give a contradiction by moments and linear programming alone. At $h=34$ a known classification leaves a single representative to test. For $31\le h\le33$ we reverse the construction. Starting with the known seven-dimensional classes, we generate possible sections in dimensions eight through ten and test whether any can extend to $49$ points.

Exhaustive generation gives the list of possible sections. Where we shorten this list, we verify an affine map from each generated section to a retained representative. We then test whether the retained sections can extend to $49$ points. Search trees, matchings and clausal certificates provide additional checks on the final exclusions.

Sections~\ref{sec:prelim}--\ref{sec:lp} give the reduction and exclude $h=30$. Sections~\ref{sec:catalogs} and~\ref{sec:results} construct the candidate families and rule out the remaining extensions. After assembling the proof, we derive the coding and APN consequences in Section~\ref{sec:consequences}. Section~\ref{sec:dim12} proves the dimension-twelve bound using a quadratic form. Section~\ref{sec:verification} describes the computations and how to verify them. We refer to the computations listed there as \comp{linear}--\comp{sat}.

\section{Sidon sets, binary codes and Walsh coefficients}\label{sec:prelim}

Write $V_d=\F^d$ and let $V_d^*$ be its dual. The character associated with $u\in V_d^*$ is $v\mapsto(-1)^{u(v)}$. The zero functional gives the trivial character.

\begin{definition}[Sections]
A $k$-section of $S$ is the intersection $S\cap\Pi$ with an affine $k$-flat $\Pi$. It is \emph{largest} if no affine $k$-flat in the given ambient space contains more points of $S$. Choosing an origin in $\Pi$ and a basis of its direction space identifies $\Pi$ with $V_k$.
\end{definition}

\paragraph{Coordinate conventions.}
In the algorithms and point lists, a vector $v=(v_0,\ldots,v_{d-1})$ has integer label $\ell(v)=\sum_{i=0}^{d-1}v_i2^i$. We order vectors by these labels. Vector addition corresponds to bitwise exclusive-or. For an integer label $c$, the functional $u_c$ takes the dot product with the binary coordinate vector of $c$.

\subsection{Sidon sets and binary codes}

\begin{definition}[Pair sums and relation codes]
For $A\subseteq V_d$, its pair-sum set is
\[
D(A)=\{a+a':a,a'\in A,\ a\ne a'\}.
\]
The set $A$ is Sidon if $|D(A)|=\binom{|A|}{2}$. For an ordering $A=\{a_1,\ldots,a_n\}$, its \emph{affine relation code} is $C_A=\ker H_A$, where $H_A$ has columns $(1,a_i)^{\mathsf T}$. Thus $C_A$ is the dual of the first-order Reed--Muller code restricted to $A$.
\end{definition}

Equality of two pair sums with a common summand forces the other summands to coincide. Thus the Sidon property excludes precisely the zero sums of four distinct points and is invariant under affine bijections.

\begin{lemma}[Affine form of the projective-systems correspondence~\cite{dodunekov-simonis}]\label{lem:relation}
Let $A\subseteq V_d$ have $n$ points and affinely span $V_d$. The code $C_A$ has dimension $n-d-1$ and every codeword has even weight. Its dual $C_A^\perp$ is the first-order Reed--Muller code $\mathrm{RM}(1,d)$ restricted to $A$. The set $A$ is Sidon if and only if $C_A$ has no nonzero word of weight less than six. If $B$ has the same size $n$ and also affinely spans $V_d$, then $C_A$ and $C_B$ are equivalent by a coordinate permutation if and only if $A$ and $B$ are affinely equivalent.
\end{lemma}

\begin{proof}
Affine spanning gives $\operatorname{rank}H_A=d+1$. The first row forces even weight. The row space consists of the evaluations on $A$ of the affine functions on $V_d$. Distinctness of the points excludes words of weight two, and a word of weight four is exactly a zero sum of four distinct points.

An affine bijection acts on the homogeneous columns by an invertible linear map fixing their first coordinate. Conversely, after a coordinate permutation giving equal kernels, the two full-row-rank matrices have equal row spaces, so $H_B=\Phi H_A$ for an invertible matrix $\Phi$. If $e_0$ is the first coordinate vector, then $e_0^{\mathsf T}\Phi H_A=e_0^{\mathsf T}H_A=\mathbf 1$. Full row rank gives $e_0^{\mathsf T}\Phi=e_0^{\mathsf T}$. Hence $\Phi$ induces an affine bijection on the chart of homogeneous coordinate one.
\end{proof}

\begin{proposition}[Sidon-set and code correspondence~\cite{cp-codes,cp-large}]\label{prop:equiv}
The following three existence statements are equivalent.

(i) There is a $49$-point Sidon set in $V_{11}$.

(ii) There is a binary linear $[48,37,5]$ code.

(iii) There is a binary linear $[49,37,6]$ code.
\end{proposition}

\begin{proof}
Given a binary linear $[48,37]$ code of minimum distance at least five, take a full-rank $11\times48$ parity-check matrix. Its columns are nonzero and distinct. Adjoining zero yields a Sidon set, since a collision would give a dependence among three or four columns. Conversely, translate a $49$-point Sidon set to contain zero and take its remaining points as the columns of $H$. There is no dependence on one, two, three, or four columns. If the columns spanned a space of dimension at most $10$, the $\binom{49}{2}=1\,176$ pair sums would lie among at most $2^{10}-1=1\,023$ nonzero vectors. Thus $H$ has rank $11$ and $\ker H$ has dimension $37$.

A binary linear $[48,37]$ code cannot have minimum distance at least six. Puncturing one coordinate would then give a binary linear $[47,37]$ code with distance at least five, and the radius-two Hamming bound would require $1+47+\binom{47}{2}\le 2^{10}$, whereas $1\,129>1\,024$. Thus a $[48,37]$ code of minimum distance at least five has distance five. Extending such a code by a parity coordinate gives a $[49,37,6]$ code, because a word of weight five extends to weight six. Conversely, puncturing any binary linear $[49,37,6]$ code preserves dimension and gives minimum distance at least five. The same Hamming bound shows that the punctured code has distance exactly five.
\end{proof}

\subsection{Walsh coefficients and sections}

For $A\subseteq V_d$, the Walsh--Fourier transform of $\mathbf{1}_A$ and its largest nontrivial magnitude are
\[
W_A(u)=\sum_{x\in A}(-1)^{u(x)},\qquad
\Lmax{A}=\max_{u\ne0}|W_A(u)|.
\]
The maximum is taken in the ambient flat specified for $A$. The value $W_A(0)$ is $|A|$, and every coefficient is congruent to $|A|$ modulo two. Under an affine change of coordinates the coefficients are permuted and may change sign, so $\Lmax{A}$ is an affine invariant. If $A$ affinely spans $V_d$, then $(-1)^jW_A(u)=|A|-2\operatorname{wt}((u(x)+j)_{x\in A})$ for $j\in\F$. These evaluation words lie in $C_A^\perp$.

\begin{lemma}[Largest hyperplane section]\label{lem:section}
For any $A\subseteq V_d$ with $d\ge1$, the largest affine hyperplane section has size $(|A|+\Lmax{A})/2$. If $A$ affinely spans $V_d$, this is $|A|-d_{\min}(C_A^\perp)$.
\end{lemma}

\begin{proof}
The two affine hyperplanes with normal $u\ne0$ have sections of sizes $(|A|\pm W_A(u))/2$. Maximizing over the normal and the sign gives the first assertion~\cite[Section~3]{cp-large}. When $A$ affinely spans $V_d$, the affine functions with nonzero linear part give evaluation words of weights strictly between $0$ and $|A|$. The minimum nonzero weight is therefore attained by such a word. The zero set of that affine function cuts out a largest hyperplane section.
\end{proof}

For $j\in\mathbb Z$, let $\eps{j}\in\{0,1\}$ be its parity. Write $\pc{x}{n}$ for the least integer $m\ge x$ with $m\equiv n\pmod 2$.

\begin{lemma}[Second and fourth moments]\label{lem:moments}
If $A\subseteq V_d$ is a Sidon set of size $n$, put
\[
M_2(d,n)=2^dn-n^2,\qquad
M_4(d,n)=2^d(3n^2-2n)-n^4.
\]
Then $\sum_{u\ne0}W_A(u)^k=M_k(d,n)$ for $k=2,4$. If $M_2(d,n)>0$, then
\[
 \Lmax{A}\ge\pc{\sqrt{M_4(d,n)/M_2(d,n)}}{n}.
\]
\end{lemma}

\begin{proof}
Character orthogonality turns the full $k$th moment into $2^d$ times the number of ordered zero sums of length $k$. For $k=2$ only equal pairs contribute. For $k=4$ the Sidon property leaves a constant tuple or two copies of each of two distinct points, giving $n+6\binom n2$. Subtract the term for the trivial character. The inequality follows from $W_A(u)^4\le \Lmax{A}^2 W_A(u)^2$ for $u\ne0$. For an affinely spanning set the two identities are the corresponding Pless power moments of the weight distribution of $C_A^\perp$, in the variable $n-2\operatorname{wt}$~\cite{pless}.
\end{proof}

\begin{definition}[Two-block extension]
For $A,B\subseteq V_d$, write $A\mid B=(A\times\{0\})\cup(B\times\{1\})$ for the extension of $A$ by the block $B$ in the opposite coset.
\end{definition}

\begin{lemma}[Two-block extensions]\label{lem:lift}
\textup{(a)} The set $A\mid B$ is Sidon if and only if $A$ and $B$ are Sidon and $D(A)\cap D(B)=\varnothing$.

\textup{(b)} The distinguished section $A$ is largest if and only if $|A|\ge |B|$ and
\begin{equation}\label{eq:lift-cap}
 |W_A(u)|+|W_B(u)|\le |A|-|B|\qquad(u\ne0).
\end{equation}
\end{lemma}

\begin{proof}
A zero sum of four distinct points meeting both parallel hyperplanes uses two points from each. It is equivalent to a common pair sum of $A$ and $B$. For $u\ne0$ the two characters extending $u$ have coefficients $W_A(u)+W_B(u)$ and $W_A(u)-W_B(u)$ on $A\mid B$. The larger absolute value is $|W_A(u)|+|W_B(u)|$. The normal to the distinguished hyperplane gives the separate condition $|A|\ge |B|$. Lemma~\ref{lem:section} then gives the largest-section test.
\end{proof}

Lemma~\ref{lem:lift} constrains the opposite block in two ways. The pair-sum condition rules out pairs of points. The Walsh inequality bounds the number of points we can select in each fiber of a linear functional. Suppose $A$ is a largest hyperplane section of $A\mid B$. For each nonzero $u$, count the points of $A$ in the two fibers of $u$. The smaller count bounds the number of points of $B$ in either fiber.

\begin{corollary}[Capacity of each fiber]\label{cor:capacity}
Suppose $|A|\ge |B|$. Then $A$ is a largest hyperplane section of $A\mid B$ if and only if, for every nonzero $u$,
\[
 |B\cap u^{-1}(j)|\le c_A(u):=\frac{|A|-|W_A(u)|}{2}
 \qquad (j=0,1).
\]
\end{corollary}

\begin{proof}
The larger of the two cardinalities is $(|B|+|W_B(u)|)/2$. Requiring this number to be at most $c_A(u)$ is equivalent to~\eqref{eq:lift-cap}. The result follows from Lemma~\ref{lem:lift}.
\end{proof}

\begin{lemma}[Mixed moment]\label{lem:mixed}
If $A,B\subseteq V_d$ and $D(A)\cap D(B)=\varnothing$, then
\[
\sum_{u\in V_d^*}W_A(u)^2W_B(u)^2=2^d|A||B|.
\]
\end{lemma}

\begin{proof}
Orthogonality counts ordered $(a,a',b,b')$ with $a+a'=b+b'$. Disjointness leaves exactly the choices $a=a'$ and $b=b'$, giving the formula.
\end{proof}

\subsection{Notation used in the reduction}

\begin{center}
\begin{tabularx}{\linewidth}{@{}lX@{}}
\toprule
Notation & Meaning\\
\midrule
$V_d,\ \Pi,\ \ell(v)$ & Binary vector space, affine flat, and integer label of a point\\
$s(d),\ D(A),\ C_A$ & Maximum Sidon size in $V_d$, pair sums of $A$, and its relation code\\
$W_A(u),\ \Lmax{A}$ & Walsh coefficient at $u$ and maximum nontrivial magnitude\\
$\eps{j},\ \pc{x}{n}$ & Parity of $j$ and least integer at least $x$ with the parity of $n$\\
$A\mid B,\ c_A(u)$ & Extension of $A$ by $B$ and capacity of each fiber of $u$ for points of $B$\\
$S_k$ & Section at dimension $k$ in a chain of successive largest sections\\
$(h,b,a,n_7)$ & Cardinalities of $(S_{10},S_9,S_8,S_7)$\\
$\mathcal E(A,N)$ & Normalized opposite blocks extending $A$ to size $N$ with $A$ a largest hyperplane section\\
$A_i,\ R_j,\ U$ & Indexed eight- and nine-dimensional representatives, and a ten-dimensional representative\\
$Q_1,Q_2,Q_3$ & Blocks outside the marked section in the four-coset setting\\
$P,\ \mathcal F$ & Candidate set and forbidden pair sums for the fourth block\\
$\mathrm{Cand}$ & Available points in a search with a fixed anchor\\
\bottomrule
\end{tabularx}
\end{center}

\section{Known bounds and classification results}\label{sec:known}

We use the bounds $s(7)\le12$, $s(8)\le18$, $s(9)\le24$ and $s(10)\le34$ recorded by Czerwinski and Pott~\cite[Table~2]{cp-large} to restrict the successive section sizes. Two classification results play a further role. The dimension-seven classes supply the initial sets for the enumeration, while the unique class of size $34$ in dimension ten allows a direct extension test.

Here is how the last two bounds follow from coding theory. A $25$-point Sidon set in $V_9$ would span $V_9$ affinely because $s(8)\le18$. The columns $(1,x)^{\mathsf T}$ indexed by these points would therefore have rank ten. As parity-check columns they give an even $[25,15]$ code of minimum distance at least six, since no two or four distinct columns sum to zero. Distance at least eight violates the radius-three Hamming bound, and Simonis~\cite{simonis} excludes distance six.

Similarly, a $35$-point Sidon set in $V_{10}$ would span affinely. Translating one point to zero and taking the remaining points as parity-check columns would give a $[34,24]$ code of minimum distance at least five. Distance at least six would give a $[33,24]$ code of distance at least five by puncturing, whereas $1+33+\binom{33}{2}=562>2^9$. Bouyukliev and Varbanov~\cite[Theorem~5.1]{bv} exclude distance five.

\begin{remark}
The dimension-eight bound also follows from Lemmas~\ref{lem:section} and~\ref{lem:moments}. A $19$-point Sidon set in $V_8$ would have a $7$-section of size at least $13$, contradicting the dimension-seven bound.
\end{remark}

\begin{lemma}\label{lem:span7}
Every Sidon set in $V_7$ with at least ten points affinely spans $V_7$.
\end{lemma}

\begin{proof}
It suffices to consider ten points. Translate one point to zero. If the remaining nine columns have rank at most six, their kernel contains a three-dimensional binary code of minimum distance at least five. Its seven nonzero words have total weight at most $9\cdot4$, since any nonzero coordinate function is one at four words. At least three of the nonzero words have even weight. Their total weight is then at least $3\cdot6+4\cdot5>9\cdot4$, a contradiction.
\end{proof}

\begin{proposition}[Dimension seven, Calta et al.~\cite{quad128}]\label{prop:known7}
All Sidon sets in $V_7$ of size at least ten are represented up to affine equivalence by the standard affine basis with one of the four extra point sets displayed below.
\[
 \{15,124\},\qquad \{15,62\},\qquad
 \{15,62,99\},\qquad \{15,62,99,87\}.
\]
Here the affine basis has labels $0,1,2,4,8,16,32,64$.
\end{proposition}

\begin{proof}
Calta et al.~\cite[Theorem~1.2]{quad128} give two classes of size ten, one of size eleven, and one of size twelve, with no larger set. For the listed sets, each extra point determines an affine relation by expressing it as the sum of an odd subset of basis points. The indicators of these relations are independent and form a basis of the affine relation code. Evaluating their nonzero sums gives respective weight-$6$ and weight-$8$ counts $(2,1)$, $(3,0)$, $(6,1)$, and $(12,3)$, with no other nonzero weights. Lemma~\ref{lem:relation} verifies the Sidon property and distinguishes the two ten-point choices by their weight distributions. The listed sets therefore represent all four classes.
\end{proof}

\begin{proposition}[Dimension ten, Bouyukliev and Varbanov~\cite{bv}]\label{prop:bv34}
All $34$-point Sidon sets in $V_{10}$ are affinely equivalent to the representative obtained from the code of Bouyukliev and Varbanov.
\end{proposition}

\begin{proof}
A $34$-point Sidon set affinely spans $V_{10}$ because its $561$ pair sums cannot fit in a direction subspace of dimension at most nine. Its affine relation code has dimension $23$, all its weights are even, and its minimum distance is at least six by Lemma~\ref{lem:relation}. If the distance were greater than six, evenness would give distance at least eight. The Hamming bound at radius three would then require $1+34+\binom{34}{2}+\binom{34}{3}=6\,580\le 2^{11}$, a contradiction. Bouyukliev and Varbanov~\cite[Theorem~5.4]{bv} show that the resulting $[34,23,6]$ code is unique up to coordinate permutation. The equivalence of codes induces affine equivalence of the point sets by Lemma~\ref{lem:relation}.

To obtain point coordinates, write the published systematic generator matrix as $[I_{23}\mid M_{\mathrm{BV}}]$. The column weights recorded in Appendix~\ref{app:large-reps} are those of the parity-check matrix $[M_{\mathrm{BV}}^{\mathsf T}\mid I_{11}]$ before projection. All are odd, as also seen from $\mathbf 1_{11}^{\mathsf T} M_{\mathrm{BV}}^{\mathsf T}=\mathbf 1_{23}^{\mathsf T}$, where $\mathbf 1_j$ is the all-ones vector of length $j$. Projection onto the first ten coordinates is an affine bijection of the odd-weight hyperplane onto $V_{10}$, since the last coordinate is determined by parity. The projected columns give $U_8$ in Appendix~\ref{app:large-reps}. The verification program checks that the projected pair sums are distinct and compares the coordinate list with the stored representative (\comp{cliques}). The uniqueness just proved means that any $34$-point Sidon set in $V_{10}$ would serve as $U_8$.
\end{proof}

\section{Reduction by successive largest hyperplane sections}\label{sec:flags}

Choosing a largest hyperplane section gives more information than a bound on its size. By Lemma~\ref{lem:lift}, its Walsh coefficients also constrain the size of the next section in the chain.

\begin{definition}[Chain of largest sections]
For $S\subseteq V_{11}$ choose nested affine flats $\Pi_{11}\supset\Pi_{10}\supset\cdots\supset\Pi_7$ with $\Pi_{11}=V_{11}$ and $\dim\Pi_i=i$. Put $S_i=S\cap\Pi_i$ and $n_i=|S_i|$. The sets $S_{11}\supseteq S_{10}\supseteq\cdots\supseteq S_7$ form a \emph{chain of largest sections} if each $S_i$ is a largest hyperplane section of $S_{i+1}$ in $\Pi_{i+1}$. For a $49$-point set we write
\[
 n_{11}=49,\qquad n_{10}=h,\qquad n_9=b,\qquad n_8=a
\]
and call $(h,b,a,n_7)$ the size profile of the chain.
\end{definition}

Each maximization takes place inside the preceding flat. In particular, $S_9$ need not be a largest $9$-section of $S_{11}$.

To see how three consecutive sizes interact, apply~\eqref{eq:lift-cap} to $S_i$ and its opposite block in $S_{i+1}$. The largest nontrivial Walsh magnitude of $S_i$ is $2n_{i-1}-n_i$. At a functional attaining this value, the coefficient of the opposite block has magnitude at least $\eps{n_{i+1}-n_i}$ by parity. Hence
\[
  2n_i-n_{i+1}\ge 2n_{i-1}-n_i+\eps{n_{i+1}-n_i}
  \qquad(8\le i\le10).
\]
We combine this inequality with the moment bound at each step.

\begin{lemma}[Bounds on a size profile]\label{lem:profile}
For any chain of largest sections of a $49$-point Sidon set, the sizes satisfy the lower bounds in Table~\ref{tab:lower} and the ranges
\begin{equation}\label{eq:ranges}
 30\le h\le34,\qquad 19\le b\le24,\qquad
 13\le a\le18,\qquad 10\le n_7\le12.
\end{equation}
They also satisfy
\begin{align}
 2h-49 &\ge 2b-h+\eps{49-h}, \label{eq:flag1}\\
 2b-h &\ge 2a-b+\eps{h-b}, \label{eq:flag2}\\
 2a-b &\ge \Lmax{S_8}+\eps{b-a}. \label{eq:flag3}
\end{align}
\end{lemma}

\begin{proof}
For an $n$-point Sidon set in dimension $d$, Lemmas~\ref{lem:section} and~\ref{lem:moments} give a largest hyperplane section of size at least
\[
 \frac{n+\pc{\sqrt{M_4(d,n)/M_2(d,n)}}{n}}{2}.
\]
Table~\ref{tab:lower} applies this formula at each step. The upper bounds of Section~\ref{sec:known} give the other ends of the ranges.

For example, at $n=49$ parity rounding gives an odd magnitude of at least $11$, hence a section of size at least $30$. Taking $i=10,9$ in the inequality for three consecutive sizes gives~\eqref{eq:flag1} and~\eqref{eq:flag2}. For $i=8$ we keep $\Lmax{S_8}=2n_7-n_8$ in~\eqref{eq:flag3}, since we can read it directly from the representatives in Section~\ref{sec:catalogs}.
\end{proof}

\begin{table}[htbp]
\centering
\caption{Lower bounds on the size of a largest hyperplane section in dimension $d$. An entry $n\mapsto m$ means that every $n$-point Sidon set has a hyperplane section of size at least $m$.}\label{tab:lower}
\begin{tabular}{@{}c@{\qquad}llllll@{}}
\toprule
$d$ & \multicolumn{6}{c}{Size of the set $\mapsto$ lower bound on the section size} \\
\midrule
11 & $49\mapsto 30$ \\
10 & $30\mapsto 19$ & $31\mapsto 20$ & $32\mapsto 20$ & $33\mapsto 21$ & $34\mapsto 21$ \\
9 & $19\mapsto 13$ & $20\mapsto 14$ & $21\mapsto 14$ & $22\mapsto 15$ & $23\mapsto 15$ & $24\mapsto 16$ \\
8 & $13\mapsto 10$ & $14\mapsto 10$ & $15\mapsto 11$ & $16\mapsto 11$ & $17\mapsto 12$ & $18\mapsto 12$ \\
\bottomrule
\end{tabular}
\end{table}

\begin{theorem}[Reduction to largest sections]\label{thm:reduction}
If $S\subseteq V_{11}$ is a $49$-point Sidon set, every chain of largest sections of $S$ has its pair $(h,b)$ in exactly one row of Table~\ref{tab:cases}. The remaining section sizes satisfy Lemma~\ref{lem:profile}.
\end{theorem}

\begin{proof}
For each $h$ in~\eqref{eq:ranges}, the lower endpoint for $b$ comes from Table~\ref{tab:lower}. Inequality~\eqref{eq:flag1} and $b\le24$ give the upper endpoint. The rows for each $h$ partition the resulting range of $b$. These bounds apply to every maximizer at each step and hence also when largest sections are tied.
\end{proof}

The last column of Table~\ref{tab:cases} gives the exclusion used in each case. At $h=34$ the classification in Proposition~\ref{prop:bv34} applies to the whole ten-dimensional section, so the exclusion is independent of $b$. For $31\le h\le33$ we group the values of $b$ as in the enumeration in Section~\ref{sec:catalogs}.

\paragraph{Why four cosets arise.}
Consider $(h,b)=(31,22)$. The nine-dimensional flat $\Pi_9$ is one of four cosets of its direction space. Its union with any other coset is a hyperplane in $V_{11}$, so each of the other three cosets contains at most $31-22=9$ points. Together they contain $49-22=27$ points. All three must therefore contain exactly nine. At $(32,23)$ the same bound of nine applies and the three sizes sum to $26$, forcing $9,9,8$. In both cases we can look for two nine-point blocks over the same nine-dimensional section before trying to place the last block. Lemma~\ref{lem:four} gives the general statement, which also applies to $(30,20)$.

\begin{table}[htbp]
\centering
\caption{Cases indexed by $h=|S_{10}|$ and $b=|S_9|$, where $S_9$ is chosen inside $S_{10}$. The final column lists the propositions used to exclude each case.}\label{tab:cases}
\small\begin{tabular}{@{}ccllr@{}}
\toprule
$h$ & Range of $b$ & Values of $b$ & Method & Proposition \\
\midrule
30 & $19$--$20$ & 19 & Two-block moment inequality & \ref{prop:h30-19} \\
   &            & 20 & Split enumerator and Farkas certificate & \ref{prop:lp} \\
31 & $20$--$22$ & 20 & Single-coset branch and bound & \ref{prop:ordinary} \\
   &            & 21 & Single-coset branch and bound & \ref{prop:ordinary} \\
   &            & 22 & Four-coset matching bounds & \ref{prop:fourterminal} \\
32 & $20$--$23$ & 20, 21 & Single-coset branch and bound & \ref{prop:ordinary} \\
   &            & 22 & Single-coset branch and bound & \ref{prop:ordinary} \\
   &            & 23 & Four-coset candidate bound & \ref{prop:fourterminal} \\
33 & $21$--$24$ & 21, 22 & Clique bound & \ref{prop:large} \\
   &            & 23, 24 & No ten-dimensional extension & \ref{prop:ten-empty} \\
34 & $21$--$24$ & all & Unique affine class and clique bound & \ref{prop:bv34}, \ref{prop:large} \\
\bottomrule
\end{tabular}
\end{table}

\subsection{Four cosets over the nine-dimensional section}

Equality in~\eqref{eq:flag1} determines the four block sizes. We will use the next two lemmas both for the linear program at $(30,20)$ and for the extension searches at $(31,22)$ and $(32,23)$.

\begin{lemma}[Four-coset sizes at equality]\label{lem:four}
Let $h,b$ arise from a chain of largest sections of a $49$-point Sidon set. Put $q=h-b$ and $\delta=\eps{49-h}$. Suppose
\begin{equation}\label{eq:saturated}
 2b-h=2h-49-\delta.
\end{equation}
Write the ambient space as $V_9\times V_2$ with the chosen $9$-flat at quotient coordinate zero, and let $A$ be the block over $0$. The other quotient coordinates can be ordered as $e_1,e_2,e_1+e_2$ so that the blocks there have sizes $q,q,q-\delta$. Any block of size $q$ together with $A$ forms a largest $10$-section in which $A$ is a largest $9$-section. Under~\eqref{eq:ranges}, the pairs $(h,b)$ giving equality are $(30,20)$, $(31,22)$, and $(32,23)$.
\end{lemma}

\begin{proof}
The union of the chosen $9$-flat with any other coset is a $10$-flat, so every outside block has at most $q$ points. The sum of the three deficits from $q$ is $3q-(49-b)=3h-2b-49=\delta$. This proves the size assertion. The two chosen cosets of size $q$ correspond to distinct nonzero quotient vectors, hence to a basis of $V_2$.

A block of size $q$ and $A$ form a section of size $h$, so it is largest. Its opposite block has size $49-h$. The coefficient magnitude on the size-$h$ section is at most $2h-49-\delta$ at each nontrivial character, by the two-block inequality of Lemma~\ref{lem:lift} and the parity of the opposite coefficient. By~\eqref{eq:saturated} and Lemma~\ref{lem:section}, every $9$-section there has size at most $b$. $A$ attains this bound. Substitution of $h=30,\ldots,34$ in~\eqref{eq:saturated} gives the stated pairs.
\end{proof}

\begin{lemma}[Four-coset Sidon criterion]\label{lem:fourblock}
Let $A,Q_1,Q_2,Q_3\subseteq V_d$ be the blocks of a set in $V_d\times V_2$ in quotient order $0,e_1,e_2,e_1+e_2$. Their union in these cosets is Sidon if and only if all four blocks are Sidon, their pair-sum sets are pairwise disjoint, and
\begin{equation}\label{eq:four-sum}
 0\notin A+Q_1+Q_2+Q_3.
\end{equation}
Translations of $Q_1$ and $Q_2$ can be chosen independently using an affine bijection fixing $A$. With $A,Q_1,Q_2$ fixed and with the first two conditions holding, a translate of $Q_3$ satisfies~\eqref{eq:four-sum} if and only if $A+Q_1+Q_2+Q_3$ is a proper subset of $V_d$.
\end{lemma}

\begin{proof}
In the quotient, the four multiplicities in a zero sum have the same parity. If all are even, the four points lie in one block or two lie in each of two blocks. If all are odd, there is one point in each block. This gives the three conditions. The shear $(x,z)\mapsto(x+\Phi z,z)$ with $\Phi:V_2\to V_d$ linear permits independent values of $\Phi(e_1)$ and $\Phi(e_2)$ and fixes $A$ pointwise. It translates $Q_3$ by their sum. Finally, translation by $t$ preserves $D(Q_3)$, and substituting $Q_3+t$ in~\eqref{eq:four-sum} requires $t$ to avoid $A+Q_1+Q_2+Q_3$.
\end{proof}

\section{Excluding a largest section of size 30}\label{sec:lp}

Suppose that a largest hyperplane section $S_{10}$ has size $30$. The other coset contains $19$ points of $S$. We distinguish two cases according to the size $b$ of a largest hyperplane section of $S_{10}$. If $b=19$, we obtain a contradiction using only the two blocks of sizes $19$ and $11$ within $S_{10}$. If $b=20$, we use all four cosets of the direction space of $\Pi_9$. In both cases we can rule out the proposed sizes without enumerating sections.

\subsection{The case \texorpdfstring{$b=19$}{b=19}}

\begin{proposition}[Two-block moment exclusion]\label{prop:h30-19}
There is no $49$-point Sidon set with successive largest section sizes $(h,b)=(30,19)$.
\end{proposition}

\begin{proof}
Write $S_{10}$ as $A\mid Q$, with $|A|=19$ and $|Q|=11$. For $u\ne0$ on $V_9$, put $\alpha_u=|W_A(u)|$ and $\beta_u=|W_Q(u)|$. By~\eqref{eq:lift-cap}, their sum is at most $8$. Both are positive odd integers, so $\alpha_u^2+\beta_u^2\le50$. Hence
\[
 \sum_{u\ne0}(\alpha_u^2-1)(\alpha_u^2+\beta_u^2)
 \le 50\sum_{u\ne0}(\alpha_u^2-1).
\]
The moments in Lemmas~\ref{lem:moments} and~\ref{lem:mixed}, with trivial terms omitted, give
\[
 \left(\sum_{u\ne0}\alpha_u^2,\sum_{u\ne0}\beta_u^2,
       \sum_{u\ne0}\alpha_u^4,\sum_{u\ne0}\alpha_u^2\beta_u^2\right)
 = (9\,367,5\,511,404\,719,63\,327).
\]
The two sides of the inequality are $453\,168$ and $442\,800$, respectively, a contradiction.
\end{proof}

\subsection{The case \texorpdfstring{$b=20$}{b=20}}

We use a Delsarte-type linear program~\cite{delsarte,ms} for the joint Walsh distribution of the four blocks. Each of the $511$ nontrivial characters of $V_9$ gives a tuple of four Walsh coefficients. We group these tuples by the sign changes described below. For each orbit, a variable counts the characters whose tuple belongs to that orbit. The moment identities fix linear combinations of these counts, and the split weight enumerator of the affine relation code gives further inequalities. We show that the resulting system has no solution even over the nonnegative reals.

Use the four blocks $A,Q_1,Q_2,Q_3$ in the quotient order of Lemma~\ref{lem:four}. Their size vector is $\boldsymbol n=(20,10,10,9)$. For a nontrivial character on $V_9$ let $v=(v_0,v_1,v_2,v_3)$ be the tuple of block Walsh coefficients. Each $v_i$ is congruent to $n_i$ modulo two and lies in $[-n_i,n_i]$. Each of $A\mid Q_1$ and $A\mid Q_2$ has size $30$ with $A$ as a largest nine-dimensional section. The nontrivial Walsh magnitudes of the full set are bounded by $11$. These facts give
\begin{gather}
 |v_0|+|v_1|\le10,\qquad |v_0|+|v_2|\le10, \label{eq:local-caps}\\
 \begin{aligned}
 |v_0+v_1+v_2+v_3|&\le11, & |v_0-v_1+v_2-v_3|&\le11,\\
 |v_0+v_1-v_2-v_3|&\le11, & |v_0-v_1-v_2+v_3|&\le11.
 \end{aligned}\label{eq:had}
\end{gather}

\begin{lemma}[Coefficient patterns]\label{lem:walsh-patterns}
The admissible tuples for nontrivial characters form $188$ orbits under the eight sign patterns that reverse an even number of coordinates.
\end{lemma}

\begin{proof}
The four sign patterns in~\eqref{eq:had} and their negatives form this group, so the constraints are invariant. Choose $v_0,v_1,v_2\ge0$. If all entries are nonzero, the two signs of $v_3$ distinguish the orbits at fixed magnitudes. If some entry is zero, one representative with $v_3>0$ suffices. Take $v_0=0,2,\ldots,10$, take $v_1,v_2=0,2,\ldots,10-v_0$, take $|v_3|=1,3,5,7,9$, and retain the allowed signs satisfying~\eqref{eq:had}. The six values of $v_0$ give $55,65,42,19,6,1$ patterns, respectively.
\end{proof}

Write $\mathcal V$ for the representatives in Lemma~\ref{lem:walsh-patterns}. The tuple $\boldsymbol n$ for the trivial character is kept separately. Let $x_v$ be the number of nontrivial characters whose tuple has representative $v$. By Lemmas~\ref{lem:moments} and~\ref{lem:mixed} and the criterion in Lemma~\ref{lem:fourblock},
\begin{align}
 \sum_{v\in\mathcal V}x_v &=511, \label{eq:lp-count}\\
 \sum_{v\in\mathcal V}x_vv_i^j &=M_j(9,n_i) && (0\le i\le3,\ j=2,4), \label{eq:lp-moments}\\
 \sum_{v\in\mathcal V}x_vv_i^2v_\ell^2
 &=512n_in_\ell-(n_in_\ell)^2 && (0\le i<\ell\le3), \label{eq:lp-mixed}\\
 \sum_{v\in\mathcal V}x_vv_0v_1v_2v_3 &=-n_0n_1n_2n_3. \label{eq:lp-product}
\end{align}
For~\eqref{eq:lp-product}, the sum of $W_AW_{Q_1}W_{Q_2}W_{Q_3}$ over all $512$ characters equals $512$ times the number of selections of one point per block with zero projected sum. Such a selection also sums to zero in the quotient, so~\eqref{eq:four-sum} rules it out. The term $n_0n_1n_2n_3$ comes from the trivial character.

A split weight records how many points we select from each of the four blocks. For a split weight $\boldsymbol k=(k_0,k_1,k_2,k_3)$ with $0\le k_i\le n_i$, set
\[
 F_{\boldsymbol k}(v)=
 \prod_{i=0}^3K_{k_i}^{(n_i)}\!\left(\frac{n_i-v_i}{2}\right),
 \qquad
 K_j^{(m)}(w)=\sum_{t=0}^j(-1)^t\binom wt\binom{m-w}{j-t}.
\]
Here $K_j^{(m)}$ is the binary Krawtchouk polynomial and out-of-range binomial coefficients are zero. The $i$th factor sums the signs of the character on all $k_i$-subsets of the $i$th block. Before passing to sign orbits, the sum of $F_{\boldsymbol k}$ over all $512$ characters is therefore $512$ times the number of subset selections whose projected sum is zero. This count is nonnegative for every split weight.

Replacing $v_i$ by $-v_i$ multiplies the $i$th factor by $(-1)^{k_i}$. We keep only split weights with all four $k_i$ of the same parity so that $F_{\boldsymbol k}$ is constant on each even sign orbit.

The same parity condition ensures that the selected points have even total cardinality and zero sum in the quotient. Dividing the character count by $512$ gives the corresponding coefficient of the split weight enumerator of the affine relation code. This is the split MacWilliams transform for these coefficients~\cite[Chapter~5, Section~6]{ms}. Its nonnegativity gives
\begin{equation}\label{eq:split}
 F_{\boldsymbol k}(\boldsymbol n)+\sum_{v\in\mathcal V}x_vF_{\boldsymbol k}(v)\ge0,
 \qquad F_{\boldsymbol k}(\boldsymbol n)=\prod_{i=0}^3\binom{n_i}{k_i}.
\end{equation}
We use the rows with $\sum_i k_i\ge6$. The split of total weight zero follows from~\eqref{eq:lp-count}. At total weights two and four the allowed splits, up to placement in the blocks, are $(2,0,0,0)$, $(4,0,0,0)$, $(2,2,0,0)$ and $(1,1,1,1)$. Their coefficients vanish by~\eqref{eq:lp-moments}--\eqref{eq:lp-product}. For the first two, the Krawtchouk polynomials in the Walsh coefficient $v$ are $(v^2-n)/2$ and $\bigl(v^4-(6n-8)v^2+3n(n-2)\bigr)/24$. The other two splits use the product of two order-two polynomials and the product of the four order-one polynomials, respectively.

\begin{proposition}[Exact linear infeasibility]\label{prop:lp}
The linear system~\eqref{eq:lp-count}--\eqref{eq:lp-product} and~\eqref{eq:split}, written as $3\,246$ inequalities in the $188$ variables $x_v$, has no nonnegative real solution. Consequently no $49$-point Sidon set has successive largest section sizes $(h,b)=(30,20)$.
\end{proposition}

\begin{proof}
Write the system as $Gx\le\boldsymbol\rho$ with integer entries throughout. Take both signed copies of each equality to obtain $32$ moment and counting rows. In each split row, move the nontrivial sum to the left with negative sign. There are $11\cdot6\cdot6\cdot5+10\cdot5^3-16=3\,214$ split rows. The products count the all-even and all-odd splits, respectively. We omit the zero split, four splits of weight two, and eleven splits of weight four.

Appendix~\ref{app:farkas} gives the row ordering and an integer Farkas certificate~\cite{farkas}. Its nonnegative multipliers $\lambda$ give the following checks, which use integer arithmetic (\comp{linear}):
\[
 \min_{v\in\mathcal V}(\lambda^{\mathsf T}G)_v=0,\qquad
 \lambda^{\mathsf T}\boldsymbol\rho=-20\,296\,410\,255\,360.
\]
A solution $x\ge0$ would imply $0\le\lambda^{\mathsf T}Gx\le\lambda^{\mathsf T}\boldsymbol\rho<0$. A $49$-point Sidon set with $(h,b)=(30,20)$ would supply a solution by counting its joint Walsh patterns, so the contradiction excludes this case.
\end{proof}

The solver is needed only to find the Farkas multipliers. Once they are known, checking the contradiction requires only integer arithmetic. This completes the two cases with $h=30$.

\section{Enumeration of intermediate sections}\label{sec:catalogs}

For $31\le h\le33$ we reverse the construction of Section~\ref{sec:flags}. Starting with the four known seven-dimensional representatives, we extend the sections one dimension at a time. We use the following notation at each stage.
\begin{center}
\begin{tabular}{@{}lccc@{}}
\toprule
Dimension & $8$ & $9$ & $10$\\
Representative & $A$ & $R$ & $U$\\
Size & $a$ & $b$ & $h$\\
\bottomrule
\end{tabular}
\end{center}

The next search determines which data we must retain. To extend a single section, we may work with any affine copy and keep track of the permitted sizes. To compare two blocks over the same nine-dimensional section, we must also keep their positions relative to that section. Lemma~\ref{lem:coverage} explains how these choices preserve all possible continuations of a chain.

\begin{definition}[Affine covering family]
An \emph{affine covering family} for a collection of point sets in $V_d$ contains an affine image of every member of that collection. Its members are called \emph{representatives}. Two representatives may be affinely equivalent.
\end{definition}

\begin{remark}[Why extra candidates are harmless]\label{rem:overapprox}
An affine bijection of a flat extends to the ambient space by extending a basis of its direction space. Thus every extension of a given section can be transported to an extension of its representative. When several marked extensions map to one representative, taking the union of their permissible sizes keeps all continuations and may admit additional ones. Dropping a necessary condition also enlarges the search space. In either case, excluding the larger family suffices.
\end{remark}

\subsection{Marked extensions and their enumeration}

\begin{definition}[Marked extension and translation class]
For a Sidon set $A\subseteq V_d$, a \emph{marked extension} is a set $A\mid B\subseteq V_{d+1}$ with distinguished hyperplane $V_d\times\{0\}$. Two opposite blocks $B$ and $B+t$ belong to the same \emph{translation class}. The shear $(x,z)\mapsto(x+zt,z)$ identifies their marked extensions. Translating $B$ preserves $D(B)$ and may interchange the two fibers of a given $u$. Both fibers have the same capacity $c_A(u)$ in Corollary~\ref{cor:capacity}.
\end{definition}

First we fix $A$ pointwise and choose one translate of $B$ in each translation class. When the next search permits it, we then compare the full sets $A\mid B$ up to affine equivalence. At that stage an affine map may move the marked section.

\begin{lemma}[Anchoring at the least pair sum]\label{lem:anchor}
Let $B\subseteq V_d$ be Sidon, with $|B|\ge2$. If the coordinate subspace with labels $[0,2^j)$, for $0\le j\le d$, has fewer than $|B|$ cosets, then the least label $\eta$ in $D(B)$ satisfies $1\le\eta<2^j$. Its unique pair can be translated to $\{0,\eta\}$ by translating either endpoint to zero. In either translate the sorted list of labels begins with $0,\eta$.
\end{lemma}

\begin{proof}
Two points of $B$ lie in the same coset, so their sum has a positive label below $2^j$. The least sum has a unique pair of endpoints by the Sidon property. In either translate each other point $p$ has label greater than $\eta$, since its sum with zero is $p$ and the sum $\eta$ is already used.
\end{proof}

We call $\{0,\eta\}$ the \emph{anchor} and $\eta$ the \emph{anchor label}.

\begin{definition}[Normal forms]\label{def:normal-form}
For a block of at least two points, its \emph{least-pair normal form} is the lexicographically least sorted list among the translates that put the pair of sum $\eta=\min D(B)$ at $\{0,\eta\}$. For extensions of seven-dimensional sets we use the \emph{indicator normal form}, which minimizes $\sum_{x\in B}2^x$ over the translates containing zero, with $x$ denoting a point label. A singleton has normal form $\{0\}$ under either convention. For $N>|A|$, write $\mathcal E(A,N)$ for the normalized opposite blocks of size $N-|A|$ whose marked extensions are Sidon and have $A$ as a largest hyperplane section.

A \emph{row} is a marked extension stored with its opposite block in normal form. A \emph{catalog} is a list of such extensions grouped by their marked section.
\end{definition}

Algorithm~\ref{alg:generation} adds points in increasing order and tests the normal form at the end. In a branch starting with the anchor $\{0,\eta\}$, the \emph{anchor bound} requires every new pair sum to have label at least $\eta$. This is orderly generation with respect to the translation action~\cite{read,kaski-ostergard}. Canonical augmentation~\cite{mckay} uses a canonical parent to avoid isomorphic copies. Here we retain marked affine copies and use explicit affine maps after generation to obtain covering families.

\begin{algorithm}[htbp]
\caption{Increasing-order generation of marked extensions}\label{alg:generation}
\begin{algorithmic}[1]
\Require Sidon set $A\subseteq V_d$, target $N$ with $1\le q=N-|A|\le |A|$, normal form
\Ensure All blocks in $\mathcal E(A,N)$
\If{$2c_A(u)<q$ for some nonzero $u$}
  \State \Return the empty list
\EndIf
\If{$q=1$ or the indicator normal form is used}
  \State Start with $X=\{0\}$
\Else
  \State Take the least $j$ with $2^{d-j}<q$
  \State Start with $X=\{0,\eta\}$ for each $1\le\eta<2^j$ outside $D(A)$
\EndIf
\For{each search state $X$}
  \State Close the branch if a fiber exceeds its capacity
  \If{$|X|=q$}
    \State Emit $X$ if it is in the chosen normal form
  \Else
    \For{each label $y>\max X$}
      \State Form the new sums $y+p$ for $p\in X$
      \If{the new sums avoid $D(A)\cup D(X)$ and obey the anchor bound}
        \State Recurse with $X\cup\{y\}$
      \EndIf
    \EndFor
  \EndIf
\EndFor
\end{algorithmic}
\end{algorithm}

Omit the capacity tests if $A$ need not be a largest hyperplane section. If $A$ must be largest, the tests can be applied either during the search or at the leaves.

\begin{lemma}[Correctness of extension generation]\label{lem:enumeration}
Algorithm~\ref{alg:generation} outputs every member of $\mathcal E(A,N)$ exactly once. With the capacity tests omitted, it outputs exactly one normalized opposite block per translation class of Sidon marked extensions of size $N$.
\end{lemma}

\begin{proof}
At a node the selected points have distinct pair sums avoiding $D(A)$, and each extension of the node uses only labels larger than those already selected. In a branch starting at $\{0,\eta\}$, the sum $\eta$ is already used and all pair sums are at least $\eta$. The new sums $y+p$ are distinct as $p$ varies, and the sum tests preserve these properties. The number of selected points in each fiber can only increase as a block grows, so a failed capacity test rules out every completion.

For completeness, take a valid block in normal form and list its points in increasing order. In the singleton and indicator cases the list starts with $0$. In the least-pair case, Lemma~\ref{lem:anchor} supplies one of the initial pairs, whose sum lies outside $D(A)$. Each successive point passes the pair-sum and capacity tests. Induction on the length of the prefix shows that the algorithm reaches the whole block, which passes the normal-form test.

Conversely, every output satisfies the Sidon condition of Lemma~\ref{lem:lift}. When capacities are imposed, Corollary~\ref{cor:capacity} and $q\le |A|$ also give the largest-section condition. The increasing list determines the branch uniquely, including the initial pair sum when one is used. Thus the algorithm outputs each normalized block exactly once.
\end{proof}

\subsection{Sections of dimension eight}

\begin{proposition}[Computer-assisted]\label{prop:dim8}
The twenty Sidon sets in Appendix~\ref{app:reps8} cover all Sidon sets of sizes $13$ through $18$ in $V_8$ up to affine equivalence.
\end{proposition}

\begin{proof}
By Table~\ref{tab:lower} and the dimension-seven bound, a largest hyperplane section has between $10$ and $12$ points. An affine change of coordinates sends this section to one of the four sets in Proposition~\ref{prop:known7}. For a fixed such set $A_0$ and target size $N$, a shear puts the remaining points in a block $B\in\mathcal E(A_0,N)$. By Lemma~\ref{lem:enumeration} it suffices to generate these blocks and exhibit an affine bijection taking each marked extension $A_0\mid B$ to a listed set. The enumeration gives $1\,382$ marked extensions, and the affine maps cover all of them by the twenty sets in Appendix~\ref{app:reps8} (\comp{gen8}). Table~\ref{tab:counts89} gives the counts by size.
\end{proof}

\subsection{Sections of dimension nine}

At this stage we need to remember which sizes $h$ of a ten-dimensional section have not been ruled out. Suppose, for example, that $h=31$ survives the tests for one marked extension and $h=32$ survives them for another. If both map to the same representative $R$, we must retain both values at $R$. For an eight-dimensional section $A$ and target size $b$, let $H(A,b)$ record the values that survive the tests before generation. After affine reduction, $H(R)$ collects these values by taking a union over all marked extensions sent to $R$.

For $A$ in Appendix~\ref{app:reps8}, put $a=|A|$. Write $\mu_d(n)$ for the lower bound in Table~\ref{tab:lower} on the largest hyperplane section of an $n$-point Sidon set in $V_d$. For $20\le b\le24$, define
\[
 H(A,b)=\left\{h\in\{31,32,33\}:\;
 \begin{array}{l}
 b\ge \mu_{10}(h),\quad a\ge \mu_9(b),\\
 2h-49\ge2b-h+\eps{49-h},\\
 2b-h\ge2a-b+\eps{h-b},\\
 2a-b\ge\Lmax{A}+\eps{b-a}
 \end{array}\right\}.
\]
The first line gives the two moment bounds, and the remaining three lines give the inequalities from the section chain. All five conditions are necessary for the sizes $(h,b,a)$ whenever $S_8$ is affinely equivalent to $A$. The tests depend on $A$ only through its size and its maximum nontrivial Walsh magnitude. The reduction allows $b=19$ only at $h=30$.

\begin{lemma}[Two Walsh obstructions]\label{lem:walsh-obstructions}
For the sets $A_6$ and $A_{16}$ numbered in Appendix~\ref{app:reps8}, we have $\mathcal E(A_6,23)=\varnothing$ and $\mathcal E(A_{16},21)=\varnothing$.
\end{lemma}

\begin{proof}
For $A=A_6$, the section has size $15$, and the nontrivial magnitudes $x=|W_A(u)|$ have multiplicities $(105,60,60,30)$ at $(1,3,5,7)$, respectively. An opposite block of size $8$ has even magnitudes $y=|W_B(u)|$, and Lemma~\ref{lem:lift} gives $x+y\le7$. Subtracting the second moment in Lemma~\ref{lem:moments} from the mixed moment in Lemma~\ref{lem:mixed}, with both trivial terms removed, gives
\[
 \sum_{u\ne0}(x^2-1)y^2
 =\bigl(256\cdot15\cdot8-(15\cdot8)^2\bigr)
  -\bigl(256\cdot8-8^2\bigr)=14\,336.
\]
The terms for $x=1$ and $x=7$ vanish. The bounds on $y$ for $x=3,5$ give an upper bound of $60\cdot 8\cdot4^2+60\cdot24\cdot2^2=13\,440$, a contradiction.

For $A=A_{16}$, the section also has size $15$, with multiplicities $(75,100,60,15,5)$ at $(1,3,5,7,9)$. The five linear functionals $u$ for which $|W_A(u)|=9$ have labels $8,37,64,128,237$. An opposite block of size $6$ would satisfy $|W_A(u)|+|W_B(u)|\le9$, forcing $W_B(u)=0$ for all five. Each of these functionals is therefore $1$ on exactly three points of $B$ and so takes the value $1$ on $\sum_{p\in B}p$. Yet their sum is the zero functional, a contradiction.
\end{proof}

\begin{proposition}[Computer-assisted]\label{prop:dim9}
There is a family of $835$ representatives $R\subseteq V_9$, each with a set $H(R)$ of sizes in $\{31,32,33\}$, with the following property. If a Sidon set $S_9$ of size $b$ with $20\le b\le24$ has a largest hyperplane section affinely equivalent to $A$ in Appendix~\ref{app:reps8}, then for every $h\in H(A,b)$ there is an affine bijection sending $S_9$ to some $R$ with $h\in H(R)$. In particular this covers every $9$-section of a chain in the reduction with $31\le h\le33$.
\end{proposition}

\begin{proof}
After fixing the largest section as $A$, a shear makes the opposite block a member of $\mathcal E(A,b)$. The size tests and Lemma~\ref{lem:walsh-obstructions} leave $24$ pairs $(A,b)$ for Algorithm~\ref{alg:generation}. Computation~\comp{gen9} generates their $99\,574$ marked extensions and checks an affine map $f_T$ from each extension $T=A\mid B$ to a representative $R$. Attach to $R$ the set
\[
 H(R)=\bigcup_{T:\, f_T(T)=R} H(A,b),
\]
where $A$ is the specified section of $T$ and $b=|T|$. By Remark~\ref{rem:overapprox}, the union retains at $R$ every value of $h$ still possible for a ten-dimensional section containing $S_9$. We number the representatives $R_1,\ldots,R_{835}$ in the order of the retained rows in \file{lift9/reps9.txt}.
\end{proof}

\begin{table}[htbp]
\centering
\caption{Enumeration and coverage in dimensions eight and nine. Each marked extension has one verified affine map to a representative.}\label{tab:counts89}
\small
\begin{tabular}{@{}rrr@{\qquad}rrr@{}}
\toprule
\multicolumn{3}{c}{Dimension $8$} & \multicolumn{3}{c}{Dimension $9$}\\
\cmidrule(r){1-3}\cmidrule(l){4-6}
Size & Extensions & Representatives & Size & Extensions & Representatives \\
\midrule
13 & 73 & 5 & 20 & $1\,696$ & 7 \\
14 & 365 & 5 & 21 & $66\,792$ & 695 \\
15 & 270 & 5 & 22 & $27\,536$ & 124 \\
16 & 506 & 3 & 23 & $3\,352$ & 8 \\
17 & 144 & 1 & 24 & 198 & 1 \\
18 & 24 & 1 & & & \\
\midrule
All & $1\,382$ & 20 & All & $99\,574$ & 835 \\
\bottomrule
\end{tabular}
\end{table}

\subsection{Sections of dimension ten}

\paragraph{When the blocks must stay in common coordinates.}
For a single-coset search we may replace $U$ by any affinely equivalent section. This reduces the $7\,683$ extensions at $(31,21)$ to $209$ inputs. At $(31,22)$ and $(32,23)$ we must compare two blocks over a common $R$. An affine change of coordinates applied separately to each whole extension could change the relative positions of the blocks. We therefore retain the normalized blocks in the coordinates of $R$, grouped by $R$, even when the resulting ten-dimensional sets are affinely equivalent.

\begin{proposition}[Computer-assisted]\label{prop:dim10}
For every $R$ in Proposition~\ref{prop:dim9} and every $h\in H(R)$, the generated list over $R$ contains every $B\in\mathcal E(R,h)$. If $(h,|R|)$ equals $(31,22)$ or $(32,23)$, each such block is retained over its specified $R$. In every other nonempty case, every $R\mid B$ is affinely equivalent to one of the representatives for the final search counted in Table~\ref{tab:c4}.
\end{proposition}

\begin{proof}
The inputs for a row of Table~\ref{tab:c4} are the representatives of size $b$ with $h\in H(R)$. Lemma~\ref{lem:enumeration} reduces the claim to generating the corresponding complete lists and, where specified, checking affine maps. Computation~\comp{gen10} gives the counts in the table. The $24$ marked extensions for $(31,20)$ serve directly as representatives. The other rows with representative counts use checked affine maps. In the two four-coset cases we retain each opposite block in the coordinates of its specified section for the final comparison.
\end{proof}

\begin{table}[htbp]
\centering
\caption{Generation in dimension ten. The third column counts nine-dimensional representatives $R$ of size $b$ with $h\in H(R)$. The last two columns describe the data retained for the final search.}\label{tab:c4}
\small
\begin{tabular}{@{}ccrrrl@{}}
\toprule
$h$ & $b$ & \shortstack{Eligible\\representatives} & \shortstack{Generated\\extensions} & \shortstack{Search\\inputs} & Form of input \\
\midrule
31 & 20 & 7 & 24 & 24 & Representative \\
31 & 21 & 695 & $7\,683$ & 209 & Representative \\
31 & 22 & 124 & $411\,288$ & $411\,288$ & Block over $R$ \\
\addlinespace
32 & 20, 21 & 23 & 74 & 4 & Representative \\
32 & 22 & 124 & $1\,735$ & 89 & Representative \\
32 & 23 & 8 & 198 & 198 & Block over $R$ \\
\addlinespace
33 & 21, 22 & 99 & 200 & 7 & Representative \\
33 & 23, 24 & 9 & 0 & 0 & --- \\
\bottomrule
\end{tabular}
\end{table}

\begin{lemma}[Coverage of section chains]\label{lem:coverage}
Suppose a $49$-point Sidon set has a chain of largest sections with profile $(h,b,a,n_7)$ and $31\le h\le33$. An affine change of coordinates in $V_{11}$ sends $S_9$ to a representative $R$ with $h\in H(R)$ and $S_{10}$ to a marked extension $R\mid B$ with $B\in\mathcal E(R,h)$. In the cases $(31,22)$ and $(32,23)$ we can choose these coordinates so that both $B$ and a second outside block of size $h-b$ belong to $\mathcal E(R,h)$ for the same $R$.
\end{lemma}

\begin{proof}
\emph{Dimension eight to nine.} Put $S_8$ at $A$ using Proposition~\ref{prop:dim8} and extend the coordinate change to the ambient space. The chain inequalities give $h\in H(A,b)$. Proposition~\ref{prop:dim9} now sends $S_9$ to a representative $R$ with $h\in H(R)$. The transported chain still has all its sizes and largest-section properties.

\emph{Dimension nine to ten.} Use coordinates on the transported $10$-flat with $R$ in its zero coset. The other block satisfies the Sidon and largest-section conditions over $R$. After a shear it is in $\mathcal E(R,h)$ and is therefore retained or covered as specified in Proposition~\ref{prop:dim10}. Replacing the $10$-section by a representative preserves its Sidon extensions and its largest-section property by Remark~\ref{rem:overapprox}.

\emph{Four-coset cases.} Lemma~\ref{lem:four} gives two outside blocks of size $h-b$, one of them in $S_{10}$. Each forms a marked extension of $R$ in which $R$ is largest. Their nonzero quotient labels form a basis, so the shear of Lemma~\ref{lem:fourblock} fixes $R$ and translates the two blocks independently. This gives both normalized blocks over the same $R$.
\end{proof}

\begin{proposition}[Empty dimension-ten extension lists]\label{prop:ten-empty}
No $49$-point Sidon set has successive largest section sizes $(h,b)=(33,23)$ or $(33,24)$.
\end{proposition}

\begin{proof}
Lemma~\ref{lem:coverage} puts the ten-dimensional section at an extension from the corresponding row of Table~\ref{tab:c4}. Proposition~\ref{prop:dim10} guarantees the completeness of that row, which is empty. At $(33,24)$, the enumeration is already empty with the largest-section test omitted.
\end{proof}

\section{Excluding extensions to 49 points}\label{sec:results}

We now use the last two columns of Table~\ref{tab:c4}. At sizes $31$ and $32$, we either search for one opposite block subject to the capacity bounds or compare pairs of blocks over a common nine-dimensional section. For the seven representatives of size $33$ and the unique representative of size $34$, a clique bound suffices. We first recall the coloring argument used in two of these searches.

\begin{lemma}[Coloring bound]\label{lem:color-bound}
If a graph has a proper coloring with $t$ colors, every clique has at most $t$ vertices. If the vertices are ordered by increasing color, a prefix ending in color $j$ has clique size at most $j$.
\end{lemma}

\begin{proof}
Each color class is independent, so a clique meets it in at most one vertex. The restricted coloring of a prefix uses only colors up to $j$.
\end{proof}

The single-coset and clique searches use greedy coloring to obtain this bound. Examining vertices in reverse color order allows the same coloring to bound each remaining prefix~\cite{tomita-seki}.

\subsection{Single-coset extensions at sizes 31 and 32}\label{sec:ordinary}

Three observations reduce the search. We translate the block so that the pair with the smallest pair-sum label has the form $\{0,\eta\}$. The Walsh bounds limit how many points we may select in each fiber of a linear functional. A graph coloring bounds how many further points we can add.

Fix a representative $U\subseteq V_{10}$ of size $h\in\{31,32\}$ and put $t=49-h$. We seek a block $B$ of size $t$ such that $U\mid B$ is Sidon and $U$ is a largest hyperplane section. For each nonzero $u\in V_{10}^*$ the two fibers $V_{u,i}=u^{-1}(i)$, $i\in\{0,1\}$, have the same capacity
\[
 c_u=\frac{h-|W_U(u)|}{2}
 \qquad(u\in V_{10}^*\setminus\{0\})
\]
by Corollary~\ref{cor:capacity}. If $2c_u<t$ for any $u$, the two fibers cannot accommodate $B$. Otherwise, Lemma~\ref{lem:anchor} with $2^6=64$ and $t\ge17>16$ gives an affinely equivalent extension with $\{0,\eta\}\subseteq B$ for some least pair-sum label $1\le\eta<64$ outside $D(U)$.

For each such $\eta$, the search uses a selected set $X$ and a set $\mathrm{Cand}$ of available points. The state represents the completions $B$ with
\[
 X\subseteq B\subseteq X\cup\mathrm{Cand}.
\]
Initially $X=\{0,\eta\}$ and $\mathrm{Cand}$ contains the points that can be added individually while preserving the pair-sum restrictions. These restrictions require distinct pair sums, avoidance of $D(U)$, and no new pair-sum label below $\eta$. At any node, put an edge between distinct $x,y\in\mathrm{Cand}$ when $x+y$ has label greater than $\eta$ and belongs to neither $D(U)$ nor $D(X)$. The candidates added in any completion must form a clique. A coloring therefore gives an upper bound on the number of points we can still add. The following recursion maintains the pair-sum restrictions on the selected set.

\begin{algorithm}[!htb]
\caption{Single-coset branch and bound}\label{alg:single}
\begin{algorithmic}[1]
\Require Representative $U$, target block size $t$, anchor label $\eta$, state $(X,\mathrm{Cand})$
\Ensure Whether the state has a completion
\If{any fiber already contains more than $c_u$ selected points}
  \State \Return false
\EndIf
\If{$|(X\cup\mathrm{Cand})\cap V_{u,i}|+c_u<t$ for some $u,i$}
  \State \Return false
\EndIf
\State Delete available points in fibers already at capacity
\If{$|X|=t$}
  \State \Return true
\EndIf
\State Greedily color the residual graph on $\mathrm{Cand}$
\For{each vertex $p$ in reverse color order}
  \If{the current prefix has color bound below $t-|X|$}
    \State \Return false
  \EndIf
  \State Set $X'=X\cup\{p\}$
  \State Keep only points in the remaining prefix individually admissible for $X'$
  \If{the recursive search with $X'$ and those points succeeds}
    \State \Return true
  \EndIf
  \State Remove $p$ and continue with the option of omitting it
\EndFor
\State \Return false
\end{algorithmic}
\end{algorithm}

\begin{lemma}[Soundness of the single-coset search]\label{lem:single-search}
Algorithm~\ref{alg:single}, applied to all admissible anchors, finds an opposite block if and only if $U$ has a $49$-point Sidon extension in which it is a largest hyperplane section.
\end{lemma}

\begin{proof}
The admissible anchors cover every possible block up to translation. For a fixed anchor and a nonzero $u$, the size of a completion is at most the number of selected or available points in one fiber of $u$ plus the capacity of the other. Once a fiber exceeds its capacity, no completion is possible. A fiber at capacity cannot contribute more points. By Lemma~\ref{lem:color-bound}, whenever the color bound for a prefix falls below $t-|X|$, that prefix contains no clique of size $t-|X|$. At a branching vertex, every possible completion either contains that point, in which case every other point must still be individually admissible after its insertion, or omits it and remains in the next prefix. The available set decreases on each branch. This proves exhaustiveness, and any accepted block satisfies both parts of Lemma~\ref{lem:lift}, since the fiber capacities are equivalent to~\eqref{eq:lift-cap} at size $t$.
\end{proof}

\begin{proposition}[Computer-assisted]\label{prop:ordinary}
For each of the $24+209+4+89=326$ ten-dimensional representatives $U$ in the single-coset cases of Table~\ref{tab:c4}, there is no Sidon extension $U\mid B$ of size $49$ in which $U$ is a largest hyperplane section.
\end{proposition}

\begin{proof}
By Lemma~\ref{lem:single-search}, it suffices to rule out a completion for each admissible anchor and each of the indicated representatives. Computation~\comp{single} does this by branch and bound on the $326$ inputs. The tree checker uses the same inputs except that it replaces four representatives by the $74$ marked extensions they cover. It therefore checks $326-4+74=396$ inputs. The verified affine maps extend the exclusion to all the original chains of largest sections.
\end{proof}

\subsection{Extensions over four cosets}\label{sec:pool}

Recall the cases $(31,22)$ and $(32,23)$ from Section~\ref{sec:flags}. In each, two nine-point blocks can be chosen over the same nine-dimensional representative $R$. Once these blocks are fixed, the four-coset criterion leaves very few possible points for the last block. The following elementary observation deals with the cases where counting these points alone does not suffice.

\begin{lemma}[Forbidden-pair matching]\label{lem:matching}
Let $P$ be a candidate set and let $\mathcal F$ be a set of forbidden pair sums. For $r\le |P|$, if $P$ contains $|P|-r+1$ disjoint pairs whose sums lie in $\mathcal F$, then every $Q\subseteq P$ satisfying $D(Q)\cap\mathcal F=\varnothing$ has fewer than $r$ points.
\end{lemma}

\begin{proof}
Such a set $Q$ must omit at least one endpoint of every forbidden pair. Disjointness forces at least $|P|-r+1$ distinct omissions.
\end{proof}

\begin{proposition}[Computer-assisted]\label{prop:fourterminal}
There is no $49$-point Sidon set with successive largest section sizes $(h,b)=(31,22)$ or $(32,23)$. Both cases have $q=h-b=9$.
\end{proposition}

\begin{proof}
Lemmas~\ref{lem:four} and~\ref{lem:coverage} allow us to take the two size-$q$ blocks $Q_1,Q_2$ from the list $\mathcal E(R,h)$ over a common $R$. Their translations can be chosen independently by Lemma~\ref{lem:fourblock}. Only pairs satisfying $D(Q_1)\cap D(Q_2)=\varnothing$ are eligible. Since their pair-sum sets are nonempty, eligible blocks are distinct. The conditions on the last block are symmetric in $Q_1,Q_2$, so we may test unordered pairs.

The last block $Q_3$ has size $r=q-\eps{49-h}$. By Lemma~\ref{lem:fourblock} it lies in the candidate set $P$ and avoids the forbidden pair sums $\mathcal F$, where
\[
 P=V_9\setminus(R+Q_1+Q_2),
 \qquad \mathcal F=D(R)\cup D(Q_1)\cup D(Q_2).
\]
Thus it suffices to show that each eligible pair has either $|P|<r$ or a matching as in Lemma~\ref{lem:matching}.

At $(31,22)$ the $411\,288$ blocks over $124$ representatives yield $1\,933\,634$ eligible pairs. Only eight pairs leave at least nine candidates. Table~\ref{tab:pool} gives a forbidden-pair matching for each of the eight, with the full coordinates in Appendix~\ref{app:matching-data}. For example, the row for $R_{368}$ leaves eleven candidates. We must omit at least one point from each of the three disjoint pairs in that row. This leaves at most eight points, and we need nine.

At $(32,23)$ the $198$ blocks over eight representatives yield just two eligible pairs, and both candidate sets are empty. The exhaustive pair enumeration and the matching checks are described in \comp{cosets}.
\end{proof}

\begin{table}[htbp]
\centering
\caption{The eight candidate sets of size at least nine for $(h,b)=(31,22)$ and their forbidden-pair matchings. The index $j$ refers to the $835$ representatives in Proposition~\ref{prop:dim9}.}\label{tab:pool}
\begin{tabular}{r r l}
\toprule
Index $j$ of $R_j$ & $|P|$ & Disjoint pairs with sums in $\mathcal F$ \\
\midrule
$368$ & $11$ & $(5,57),(24,138),(156,184)$ \\
$415$ & $9$ & $(45,106)$ \\
$427$ & $9$ & $(98,175)$ \\
$440$ & $10$ & $(110,167),(189,253)$ \\
$442$ & $9$ & $(7,81)$ \\
$448$ & $10$ & $(167,178),(180,206)$ \\
$456$ & $9$ & $(61,142)$ \\
$824$ & $10$ & $(33,49),(114,124)$ \\
\bottomrule
\end{tabular}
\end{table}

\subsection{Extensions at sizes 33 and 34}\label{sec:large}

For sections of sizes $33$ and $34$, a weaker test already gives a contradiction. We drop the requirement that $U$ be largest and, after fixing an anchor, impose only pairwise restrictions on the remaining points. Every genuine completion still passes these necessary tests (Remark~\ref{rem:overapprox}).

\begin{proposition}[Computer-assisted]\label{prop:large}
For each of the eight sets $U$ in Appendix~\ref{app:large-reps}, there is no block $B\subseteq V_{10}$ of size $49-|U|$ for which $U\mid B$ is Sidon. The eight sets are the seven size-$33$ representatives in Table~\ref{tab:c4} and the size-$34$ representative of Proposition~\ref{prop:bv34}.
\end{proposition}

\begin{proof}
Let $U$ be one of the representatives and $t=49-|U|$. Since $t\ge15>8$, Lemma~\ref{lem:anchor} with $2^7=128$ gives an anchor $\{0,\eta\}$ with $1\le\eta<128$. For every $\eta\notin D(U)$ put
\[
 \mathcal F_\eta=D(U)\cup\{0,\ldots,\eta\},
 \qquad \mathrm{Cand}_\eta=\{x\in V_{10}:x,x+\eta\notin\mathcal F_\eta\}.
\]
The remaining $t-2$ points lie in $\mathrm{Cand}_\eta$, since the pair sum $\eta$ has already been used. Join distinct $x,y\in\mathrm{Cand}_\eta$ when $x+y\notin\mathcal F_\eta$. A Sidon extension would give a clique of size $t-2$ in this graph.

To test for such a clique, greedily color the graph and branch on vertices in reverse color order. A clique using the current vertex must continue in its neighborhood within the remaining prefix. The inclusion branch restricts to that neighborhood and lowers the target size by one. The omission branch removes the vertex and keeps the same target. Lemma~\ref{lem:color-bound} closes any prefix whose color bound is smaller than the number of vertices still needed. Induction on the number of available vertices shows that the search covers all cliques of the target size.

Computation~\comp{cliques} considers all $127$ anchor labels for each representative and discards those in $D(U)$. The remaining $272$ graphs for size $33$ and $40$ for size $34$ have no clique of the required size.
\end{proof}

\section{Proof of the main theorem}

\begin{proof}[Proof of Theorem~\ref{thm:main}]
Suppose that a $49$-point Sidon set exists and choose a chain of largest sections. Theorem~\ref{thm:reduction} places its pair $(h,b)$ in Table~\ref{tab:cases}. We follow the rows of that table.

\begin{itemize}
\item At $h=30$ the moment contradiction excludes $b=19$ and the linear certificate excludes $b=20$ (Propositions~\ref{prop:h30-19} and~\ref{prop:lp}).
\item At $h=31$ or $32$, the coverage lemma (Lemma~\ref{lem:coverage}) reduces the chain to the inputs counted in Table~\ref{tab:c4}. For $(31,22)$ and $(32,23)$ it supplies two nine-point blocks over the same representative. The four-coset argument rules out both cases (Proposition~\ref{prop:fourterminal}). In all other cases at these two sizes, the ten-dimensional section is covered by one of the $326$ inputs excluded by the single-coset search (Proposition~\ref{prop:ordinary}).
\item At $h=33$ the extension lists for $b=23,24$ are empty (Proposition~\ref{prop:ten-empty}). For $b=21,22$ the coverage lemma leaves seven representatives. At $h=34$ the classification in Proposition~\ref{prop:bv34} leaves just one. The clique bound excludes extensions of all eight (Proposition~\ref{prop:large}).
\end{itemize}

This rules out a $49$-point Sidon set. Proposition~\ref{prop:equiv} gives both code nonexistence statements.
\end{proof}

\section{Consequences for binary codes and APN maps}\label{sec:consequences}

\begin{proof}[Proof of Corollary~\ref{cor:s11}]
Every Sidon set of more than $48$ points contains a $49$-point subset. Theorem~\ref{thm:main} therefore gives the upper bound, and Chen's construction gives equality (Appendix~\ref{app:witness}). A binary linear code of redundancy $11$ and distance at least five gives a Sidon set one point larger by adjoining zero to the parity-check columns. Hence its length is at most $47$, attained by Chen's code.
\end{proof}

\subsection{Minimum distances of binary linear codes}

\begin{proof}[Proof of Corollary~\ref{cor:codes}]
Theorem~\ref{thm:main} gives $d_2(48,37)\le4$. Puncturing any binary linear $[49,37]$ code of minimum distance at least six gives a $[48,37]$ code of minimum distance at least five and is injective on the code. Hence $d_2(49,37)\le5$. The matching lower bounds are given in Grassl's tables~\cite{grassl}.
\end{proof}

Shortening a binary linear code in one coordinate lowers the length by one and the dimension by at most one, without lowering the minimum distance. If necessary we take a subcode to attain the specified dimension. It follows that
\[
 d_2(n,n-11)\le4\quad (n\ge48),\qquad
 d_2(n,n-12)\le5\quad (n\ge49).
\]
For the second inequality one can first puncture and then apply the first inequality. To attain distance four in the first family up to length $2^{10}$, take distinct parity-check columns $(1,x)$ with $x\in V_{10}$, including an affine basis. The rank is $11$. The first coordinate excludes odd dependencies and distinctness excludes dependencies of size two. In the second family, shortening the tabulated cyclic $[65,53,5]$ code~\cite{grassl} gives the matching lower bound up to length $65$.

The first two rows of Table~\ref{tab:code-improvements} give the resulting improvements. The previously exact entries at $[58,47]$ and $[59,47]$ already imply the respective upper bounds for larger lengths by shortening. Proposition~\ref{prop:long-codes} in Section~\ref{sec:dim12} gives the last three rows.

\begin{table}[htbp]
\centering
\caption{Bounds on the optimal minimum distance $d_2(n,k)$. The first three rows compare with Grassl's tables~\cite{grassl}. At redundancy $13$ the earlier upper bound follows by puncturing and applying the earlier bound at redundancy $12$. The lower bound for lengths $83$ through $85$ follows from Grauman and Sobolev~\cite[Theorem~9]{grauman-sobolev}.}\label{tab:code-improvements}
\begin{tabular}{@{}rlll@{}}
\toprule
Redundancy $n-k$ & Length $n$ & Earlier bounds & New bounds \\
\midrule
11 & 48--57 & $[4,5]$ & $4$ \\
12 & 49--58 & $[5,6]$ & $5$ \\
12 & 82--88 & $[4,5]$ & $4$ \\
13 & 83--85 & $[5,6]$ & $5$ \\
13 & 86--89 & $\le6$ & $\le5$ \\
\bottomrule
\end{tabular}
\end{table}

\subsection{APN maps}\label{sec:apn}

A map $F:V_m\to V_m$ is \emph{almost perfect nonlinear} (APN) if $F(x+\alpha)+F(x)=\beta$ has at most two solutions $x$ for every $\alpha\ne0$ and every $\beta$. Its graph $\Gamma_F\subseteq V_{2m}$ is Sidon if and only if $F$ is APN~\cite{ccz,cp-large}. Indeed, solutions occur in pairs $\{x,x+\alpha\}$, and these pairs are in bijection with pairs of graph points of sum $(\alpha,\beta)$. Distinct graph points always have distinct first coordinates, so all pair sums arise in this way with $\alpha\ne0$.

The \emph{linearity} $L(F)$ is the maximum~\cite{carlet} of
\[
\left|\sum_{x\in V_m}(-1)^{u(x)+v(F(x))}\right|
\]
over $u,v\in V_m^*$ with $v\ne0$. The nontrivial graph coefficients with $v=0$ vanish, so $L(F)=\Lmax{\Gamma_F}$. The \emph{nonlinearity} $\operatorname{NL}(F)$ is the least Hamming distance from a component $v\circ F$ with $v\ne0$ to an affine Boolean function. The distance from $v\circ F$ to $u+j$ is $(2^m-(-1)^jW_{\Gamma_F}(u,v))/2$. Thus $\operatorname{NL}(F)=2^{m-1}-L(F)/2$.

For $m=6$, the previous bound $s(11)\le58$ gave $L(F)\le52$ by the graph-section argument of Czerwinski and Pott~\cite[Corollary~3.6]{cp-large}. Beierle and K\"olsch~\cite{beierle-koelsch} proved $L(F)\le 2^m-6$ for $m\ge5$, which gives $58$ at $m=6$.

\begin{proof}[Proof of Corollary~\ref{cor:apn}]
By Lemma~\ref{lem:section}, a graph $\Gamma_F$ of size $64$ has a hyperplane section of size $32+L(F)/2$. The graph is Sidon and so is the section, which lies in a copy of $\F^{11}$. Corollary~\ref{cor:s11} gives $L(F)\le32$. To see that equality is attained, consider the APN polynomial
\[
 F(x)=x^3+z^{11}x^5+z^{13}x^9+x^{17}+z^{11}x^{33}+x^{48},
 \qquad z^6+z^4+z^3+z+1=0.
\]
Here $1,z,\ldots,z^5$ is the polynomial basis of $\mathbb F_{64}$. The map $F$ represents CCZ class $2.5$ in Table~5 of the ePrint version of Edel and Pott~\cite{edel-pott}, where it is cross-indexed as number $7$ of Browning et al.~\cite{browning}.

For every nonzero direction $\alpha$, the derivative $x\mapsto F(x+\alpha)+F(x)$ takes $32$ distinct values on $64$ inputs. For $x=\sum_{i=0}^5 x_i z^i$, the component with label $13$ is
\[
 u_{13}(F(x))=(x_2+x_3)(x_3+x_4+x_5)+x_0+x_2+x_5.
\]
Adding the input linear form $u_{37}(x)=x_0+x_2+x_5$ leaves the product of two independent linear forms. This product is one on $16$ inputs, giving Walsh coefficient $64-2\cdot16=32$. The derivative counts and the component identity can be checked directly by field arithmetic, as in \comp{examples}. Substituting $L(F)=32$ in the nonlinearity formula gives $\operatorname{NL}(F)=16$.
\end{proof}

\section{Quadratic forms and the bound in dimension twelve}\label{sec:dim12}

The bound $s(11)\le48$ limits the imbalance between the two sides of every hyperplane in $V_{12}$. For a Sidon set of size $83$, Lemma~\ref{lem:moments} gives a largest section of size at least $47$, leaving both $47$ and $48$ possible. To exclude this set we exploit an additional restriction on its Walsh coefficients. After a translation, every linear functional has even weight on the set. Halving these weights and reducing modulo two gives a quadratic form. We first prove that its polar map is invertible. We then use this map to compare the Walsh coefficients with the multiplicities of pair sums.

The key step is to evaluate a convolution in two ways. The resulting identity gives two expressions for the same function. By Parseval's identity, one expression gives an upper bound for its squared norm. The other determines its values modulo $64$ and forces a larger lower bound.

\subsection{Four Walsh magnitudes}

To prove the upper bound in Corollary~\ref{cor:dim12}, suppose for a contradiction that $S$ is an $83$-point Sidon set in $V=V_{12}$. Write $N=|V|=4096$. For a real function $h$ on $V$ put
\[
  \widehat h(u)=\sum_{x\in V}h(x)(-1)^{u(x)},\qquad u\in V^*.
\]
We use the same convention on $V^*$, identifying its dual with $V$. Thus $\widehat{\mathbf{1}_{S}}=W_S$, the double transform is multiplication by $N$, and $\sum_u\widehat h(u)^2=N\sum_x h(x)^2$. Write $\delta_0$ for the indicator of the origin on either space and $\mathbf 1$ for the constant function one. Convolution is given by $(h_1*h_2)(x)=\sum_y h_1(y)h_2(x+y)$.

Since $83$ is odd, translating $S$ by the sum of its points makes $\sum_{s\in S}s=0$.
For $u\in V^*$, the weight $w(u)=|\{s\in S:u(s)=1\}|$ is even.
By Corollary~\ref{cor:s11}, for $u\ne0$ each of the two sections has at most $48$ points. Hence
$35\le w(u)\le48$. We add one copy of the origin so that every Walsh coefficient is divisible by four. Define
\[
  A=\mathbf{1}_{S}+\delta_0,\qquad W=\widehat A,\qquad
  q(u)=w(u)/2\bmod 2,\qquad f(u)=(-1)^{q(u)}.
\]
Here $A$ is a multiplicity function, with $A(0)=2$ if $0\in S$. Its transform is $W=W_S+1$. Since
$W(u)=84-2w(u)$, we have $W(0)=84$ and
\begin{equation}\label{eq:d12-mags}
  u\ne0\quad\Longrightarrow\quad
  |W(u)|\in
  \begin{cases}
  \{4,12\},& f(u)=1,\\
  \{0,8\}, & f(u)=-1.
  \end{cases}
\end{equation}
To see that $q$ is a quadratic form, count the points on which both $u$ and $v$ take the value one. Subtracting twice this count from $w(u)+w(v)$ gives $w(u+v)$, whence
\[
 q(u+v)+q(u)+q(v)=\sum_{s\in S}u(s)v(s)=v(Ku)
 \quad\text{in }\F,\qquad Ku=\sum_{s\in S}u(s)s.
\]
The associated bilinear form is alternating. Its polar map
$K:V^*\to V$ therefore has even rank.

\subsection{Moments and the rank of the polar map}

Let $D=D(S)$, so
$|D|=\binom{83}{2}=3403$. Put $a=\mathbf{1}_{S}(0)$ and let $t$ count
unordered triples of distinct points of $S$ summing to zero.
Two such triples cannot share a point, by uniqueness of pair sums.
Thus $t\le27$. If $a=1$, then $t=0$, since a triple and the
origin would give four distinct points summing to zero. In this case $S\cap D=S\setminus\{0\}$. If $a=0$, the points in $S\cap D$ are precisely those in the $t$ triples. In either case $|D\cap S|=82a+3t$. Counting ordered pairs gives
\[
 A*A=84\delta_0+2\mathbf{1}_{S}+2\mathbf{1}_{D}.
\]
The value at zero gives the second moment. For the fourth moment, apply Parseval to $A*A$, using $\sum_x(A*A)(x)^2=84^2+4|S|+4|D|+336a+8|S\cap D|$. Both moments here include the trivial character.
\begin{equation}\label{eq:d12-moments}
 \sum_u W(u)^2=N(84+2a),\qquad
 \sum_u W(u)^4=N(21\,000+24t+992a).
\end{equation}
We will use the transform $F$ of $f$ and its value $H$ at zero, the signed second moment $T$, and the zero set $Z$ of $W$ and its size $z$. Write
\[
 F=\widehat f,\quad H=F(0),\quad T=\sum_u f(u)W(u)^2,\quad
 Z=\{u:W(u)=0\},\quad z=|Z|.
\]
For $u\ne0$, the four magnitudes in \eqref{eq:d12-mags} give
\[
 W^4=112W^2+48fW^2-1152(1+f).
\]
At zero one must add $(84^2-16)(84^2-144)$ to the right-hand side.
Summing and using \eqref{eq:d12-moments} gives
\begin{equation}\label{eq:d12-T}
 T-24H=73\,728+2048t+65\,536a .
\end{equation}
The characters with $f=-1$ contribute with opposite signs to $T$ and $\sum W^2$. Of these, exactly $(N-H)/2-z$ have magnitude $8$ and the others have magnitude zero. Thus
\[
  T=\sum_u W(u)^2-128\bigl((N-H)/2-z\bigr).
\]
Moving the term $64H$ to the left gives a quantity $I$ with a lower bound independent of the quadratic form. Eliminating $T$ using~\eqref{eq:d12-T} also determines $z$. We obtain
\begin{align}
 I:=T-64H&=81\,920+8192a+128z,\label{eq:d12-I}\\
 z&=-64+16t+448a-\tfrac5{16}H.\label{eq:d12-z}
\end{align}

In particular, $I\ge81\,920$. We will bound $I$ from above in terms of the rank of $K$ and compare the two bounds.

\begin{lemma}\label{lem:dim12-rank}
The polar map $K$ is invertible and $0\notin S$.
\end{lemma}

\begin{proof}
Write $\operatorname{rank} K=2k$ and $b=2^{12-k}$.
We bound $I$ in two ways. The first counts the positive values of $F$, and the second uses the pair sums missing from $D$.

The transform $F$ is supported on an affine $2k$-flat $L$
and is equal to $b$ or $-b$ there. Indeed, expanding the square
and summing over one character gives
\[
 F(x)^2=N\sum_{v\in\ker K}(-1)^{q(v)+v(x)}.
\]
The restriction of $q$ to $\ker K$ is linear, so the sum vanishes
unless $v(x)=q(v)$ for every $v\in\ker K$. These equations define
$L$, and on $L$ the right-hand side is $b^2$.
Since $\sum_x F(x)=N f(0)=N$, the number of positive values is
$(4^k+2^k)/2$.

Let $d_k$ be the largest integer at most 83 satisfying
$\binom{d_k}{2}\le4^k-1$. Then $|S\cap L|\le d_k$ by pair counting.
Using $T=\sum_x F(x)(A*A)(x)$ gives the first upper bound
\begin{equation}\label{eq:d12-first}
 I=20H+2\sum_{x\in S}F(x)+2\sum_{x\in D}F(x)
 \le b(20+2d_k+4^k+2^k).
\end{equation}

For a second bound put $M=V\setminus(\{0\}\cup D)$, of size 692.
For nonzero $u$,
\[
 \widehat{\mathbf{1}_{M}}(u)=\frac{81-\widehat{\mathbf{1}_{S}}(u)^2}{2},\qquad
 |\widehat{\mathbf{1}_{M}}(u)|\le44,
\]
by the identity $\mathbf{1}_{S}*\mathbf{1}_{S}=83\delta_0+2\mathbf{1}_{D}$ and the bound $|W_S(u)|\le13$.
Write $L=x_0+U$. Orthogonality gives
\[
 |M\cap L|=\frac{1}{|U^\perp|}\sum_{u\in U^\perp}(-1)^{u(x_0)}\widehat{\mathbf{1}_{M}}(u).
\]
Since $|U^\perp|=N/4^k$, we get
\[
 |M\cap L|\le \frac{692+44(N/4^k-1)}{N/4^k}
              =44+648\cdot4^k/N.
\]
Substitute $\sum_D F=N-H-\sum_M F$ into \eqref{eq:d12-first} to get
\begin{equation}\label{eq:d12-second}
 I\le 8192+18b+2b\bigl(d_k+44+648\cdot4^k/N\bigr).
\end{equation}
The table gives the smaller of \eqref{eq:d12-first} and \eqref{eq:d12-second}
at each rank and the corresponding value of $d_k$.
\begin{center}
\small
\setlength{\tabcolsep}{4pt}
\begin{tabular}{@{}lrrrrrrr@{}}
\toprule
$k$&0&1&2&3&4&5&6\\
$d_k$&1&3&6&11&23&45&83\\
Upper bound on $I$&98\,304&65\,536&53\,248&58\,368&67\,840&74\,752&108\,544\\
\bottomrule
\end{tabular}
\end{center}
By \eqref{eq:d12-I}, $I\ge81\,920$, excluding $1\le k\le5$.
For $k=0$, if $H\le0$, retaining $20H$ in \eqref{eq:d12-first}
gives $I\le16\,384$. Otherwise $H=4096$, and \eqref{eq:d12-z} gives
$z<0$ even with $t\le27$ and $a\le1$.
Thus $k=6$ and $H=64\sigma$ for $\sigma\in\{-1,1\}$.
If $a=1$, then \eqref{eq:d12-T} gives
$I\ge139\,264-40\cdot64>108\,544$. Therefore $a=0$.
\end{proof}

\subsection{Missing and repeated pair sums}

We now count pair sums in $S\cup\{0\}$, whose indicator is $A$ by Lemma~\ref{lem:dim12-rank}. For $x\ne0$, let $C(x)$ be $1$ if the sum is missing, $0$ if it occurs once, and $-1$ if it occurs twice. Set $C(0)=0$.
We normalize $F$ and write $C$ in terms of the convolution $A*A$, obtaining
\[
  g=F/64,\qquad
  C=\mathbf1+41\delta_0-\tfrac12 A*A
   =\mathbf1-\delta_0-\mathbf{1}_{S}-\mathbf{1}_{D} .
\]
Thus $g$ takes values $\pm1$. For $x\ne0$, $C(x)$ is $1$ minus the number of unordered pairs in $S\cup\{0\}$ summing to $x$. It is $-1$ at the $3t$ points of $S\cap D$, and it is $+1$ at $609+3t$ points, since $\sum C=609$.
We also have
\begin{equation}\label{eq:d12-chat}
 \widehat C=N\delta_0+41\mathbf1-\tfrac12 W^2 .
\end{equation}
We will need an upper bound on the number of missing sums $x$ with $g(x)=1$. Put $B=(C+gC)/2$, so $B=C$ where $g=1$ and $B=0$ elsewhere. From $\sum g=64$, $g(0)=\sigma$ and
\eqref{eq:d12-T} with $a=0$,
\[
 \sum_x g(x)C(x)=64+41\sigma-T/128=-512+29\sigma-16t .
\]
Put $r=(97+29\sigma)/2$. Then $\sum B=r-8t$.
Since $B$ has at most $3t$ negative entries,
\begin{equation}\label{eq:d12-B}
 0\le|\{x:B(x)=1\}|\le r-5t,\qquad
 \sum_x B(x)^2\le r-2t.
\end{equation}
Combining this with \eqref{eq:d12-z} yields
\begin{equation}\label{eq:d12-choices}
 \begin{array}{c|c|c|c}
 \sigma&r&z&\text{possible }t\\ \hline
 -1&34&16t-44&3,\ldots,6\\
 +1&63&16t-84&6,\ldots,12
 \end{array}
\end{equation}

\subsection{Two estimates for the same squared norm}

\begin{proof}[Proof of Corollary~\ref{cor:dim12}]
Czerwinski and Pott~\cite[Table~2]{cp-large} give the lower bound $66$. For the upper bound it suffices to contradict the existence of the set $S$ considered above, since every larger Sidon set contains an $83$-point subset.

Lemma~\ref{lem:dim12-rank} identifies $V^*$ with $V$ by $u\mapsto Ku$. We use this identification to evaluate $g*C$ in two ways.

First we transform the convolution. By \eqref{eq:d12-mags} and
\eqref{eq:d12-chat}, we obtain the identity
\[
 f\widehat C=\widehat C-9\mathbf1+9f-64\mathbf{1}_{Z} .
\]
Indeed, where $f=-1$, $\widehat C$ equals 9 off $Z$ and 41 on $Z$.
As $\widehat g=64f$, inversion gives
\begin{equation}\label{eq:d12-convolution}
 g*C=64C-576\delta_0+9g-\widehat{\mathbf{1}_{Z}}.
\end{equation}
Next we use the quadratic form to evaluate the convolution at $Ku$. Every $x\in V$ has a unique expression $x=Ku$.
Translating the index of summation in $F$ by $u$ gives
\[
 g(Ku+y)=f(u)(-1)^{u(y)}g(y),\qquad g(Ku)=\sigma f(u).
\]
Writing $gC$ for the pointwise product, we obtain
\[
 (g*C)(Ku)=f(u)\widehat{gC}(u)=f(u)\bigl(2\widehat B(u)-\widehat C(u)\bigr).
\]
Comparing with \eqref{eq:d12-convolution}, we obtain, for $u\ne0$,
\begin{equation}\label{eq:d12-R}
 \begin{aligned}
 R(u)&:=64C(Ku)+f(u)\bigl(\widehat C(u)+9\sigma\bigr)\\
     &=2f(u)\widehat B(u)+\widehat{\mathbf{1}_{Z}}(Ku).
 \end{aligned}
\end{equation}

The two expressions in \eqref{eq:d12-R} lead to incompatible estimates. The second involves transforms of functions with small support, while the first fixes $R(u)$ modulo $64$. Applying $(x+y)^2\le2x^2+2y^2$ and Parseval's identity to the second expression gives
\begin{equation}\label{eq:d12-boundR}
 \sum_{u\ne0} R(u)^2
 \le N\left(8\sum_x B(x)^2+2z\right)
 \le N\bigl(8(r-2t)+2z\bigr).
\end{equation}
For the lower bound we consider the two possible signs of $H$ separately.

\smallskip
\noindent\emph{Case $\sigma=-1$.}
By \eqref{eq:d12-choices} the last factor in \eqref{eq:d12-boundR} is
$184+16t\le280$. Among the nonzero $u$, exactly
$(N+H)/2-1=2015$ have $f(u)=1$.
For each of these, $\widehat C(u)\in\{33,-31\}$, so
$R(u)\equiv24\pmod{64}$. It follows that
\[
 1\,160\,640=2015\cdot24^2
 \le\sum_{u\ne0}R(u)^2\le4096\cdot280=1\,146\,880,
\]
a contradiction.

\smallskip
\noindent\emph{Case $\sigma=1$.}
Now the last factor in \eqref{eq:d12-boundR} is $336+16t\le528$.
The $2079$ nonzero $u$ with $f(u)=1$ have
$R(u)\equiv-22\pmod{64}$. The $2016-z$ characters with $f(u)=-1$
outside $Z$ have $\widehat C(u)=9$, hence $R(u)\equiv-18\pmod{64}$.

For the characters with $f(u)=-1$ and $u\notin Z$, the congruence gives $|R(u)|\ge18$. When $C(Ku)=1$, we have the stronger conclusion $R(u)=46$. We count how often this happens.
Among the $609+3t$ points $x$ with $C(x)=1$, at most
$63-5t$ have $g(x)=1$ by \eqref{eq:d12-B}.
The others have $f(K^{-1}x)=-1$. Discarding the points of $K(Z)$
leaves at least
\[
 609+3t-(63-5t)-z=630-8t\ge534
\]
characters $u\notin Z$ with $f(u)=-1$ and $C(Ku)=1$.
For these characters we can replace $18^2$ by $46^2$ in the lower bound. Since $z\le108$,
\[
 \begin{aligned}
 \sum_{u\ne0} R(u)^2
 &\ge2079\cdot22^2+1908\cdot18^2+534(46^2-18^2)\\
 &=2\,581\,356>2\,162\,688=4096\cdot528.
 \end{aligned}
\]
This also contradicts \eqref{eq:d12-boundR}. Both signs have been
excluded, completing the proof.
\end{proof}

\subsection{Further bounds for binary linear codes}

\begin{proposition}\label{prop:long-codes}
At redundancy $12$ we have $d_2(n,n-12)\le4$ for $n\ge82$, with equality for $82\le n\le2^{11}$. At redundancy $13$ we have $d_2(n,n-13)\le5$ for $n\ge83$, with equality for $83\le n\le85$.
\end{proposition}

\begin{proof}
A binary linear code of length $n$, redundancy $12$ and minimum distance at least five gives an $(n+1)$-point Sidon set in $V_{12}$ by adjoining zero to the parity-check columns. Corollary~\ref{cor:dim12} forces $n\le81$. For $82\le n\le2^{11}$, take distinct parity-check columns $(1,x)^{\mathsf T}$ with $x\in V_{11}$, including the columns corresponding to an affine basis. This gives rank $12$ and distance at least four.

Puncturing a code of redundancy $13$ and distance at least six preserves its dimension and gives a code of redundancy $12$ and distance at least five. Its length is at most $81$, so the original length is at most $82$.

The binary linear $[85,72,5]$ code of Grauman and Sobolev~\cite[Theorem~9]{grauman-sobolev} attains the bound at length $85$. Shortening it in one or two coordinates preserves minimum distance at least five and reduces the dimension by at most the number of deleted coordinates. Taking a subcode if necessary gives the matching lower bounds at $(n,k)=(84,71)$ and $(83,70)$.
\end{proof}

\section{Computational verification and reproducibility}\label{sec:verification}

The proof of Theorem~\ref{thm:main} requires two kinds of exhaustive search. We generate the possible sections in dimensions eight through ten, then rule out completions of the retained sections. An affine map proves that a particular generated extension is covered by a representative. Completeness of the generated family rests on the enumeration argument and its implementation. In the four-coset cases we must also enumerate all compatible pairs of blocks over a common representative.

Table~\ref{tab:evidence} identifies the checks used at each stage. Computation~\comp{linear} checks the linear certificate. Computations~\comp{gen8}--\comp{gen10} generate the sections and verify the reductions. Computations~\comp{single}--\comp{cliques} exclude completions, and \comp{examples} checks the examples. The search trees in \comp{single} and the clausal certificates in \comp{sat} provide additional checks on the supplied inputs. All proof decisions use exact integer or bit arithmetic. The argument in Section~\ref{sec:dim12} requires no additional search.

We use \emph{replay} to mean rerunning the computations with the supplied programs. The full geometric replay suffices for the exclusions in Table~\ref{tab:cases}. It requires no separate certificate archives.

\begin{table}[htbp]
\centering
\caption{Computations and the evidence for each claim. The identifiers in the first column refer to the descriptions below.}\label{tab:evidence}
\small
\begin{tabularx}{\linewidth}{@{}lXX@{}}
\toprule
Check & Claim & Evidence\\
\midrule
\comp{linear} & Infeasibility at $(30,20)$ & Integer Farkas multipliers\\
\comp{gen8}--\comp{gen10} & The families cover all admissible section chains & Exhaustive generation, explicit affine maps and transfer of permissible sizes\\
\comp{single} & No single-coset completion & Branch-and-bound search or checked search trees\\
\comp{cosets} & No four-coset completion & Exhaustive pair enumeration, forbidden-pair matchings and empty candidate sets\\
\comp{cliques} & No completion of the eight sections of sizes $33$ and $34$ & Clique bounds on the candidate graphs\\
\comp{examples} & Attainment of the size and linearity bounds & Point coordinates and finite-field identities\\
\comp{sat} & Optional checks of the exclusions for \comp{cosets} and \comp{cliques} & Geometric reductions, regeneration of the formulas and clausal proof checks\\
\bottomrule
\end{tabularx}
\end{table}

\subsection{Linear infeasibility and generation of sections}\label{sec:programs}

\smallskip
\noindent\complabel{linear}{C1}\textbf{\comp{linear}. Linear infeasibility.}
Appendix~\ref{app:farkas} lists the nonzero multipliers and identifies their rows. The checker \file{research/split/check_lp30.py} reconstructs the inequalities of Section~\ref{sec:lp} and verifies the multipliers in \file{research/split/lp30_universal.json} using integer arithmetic.

\smallskip
\noindent\complabel{gen8}{C2}\textbf{\comp{gen8}. Dimension eight.}
The generation and affine-map programs in \file{reduction8/} start from the published dimension-seven representatives (Proposition~\ref{prop:known7}). The replay checks one map per generated row, for $1\,382$ maps.

\smallskip
\noindent\complabel{gen9}{C3}\textbf{\comp{gen9}. Dimension nine.}
The script \file{research/paper/artifact/replay9.py} selects the $24$ cases needed for $31\le h\le33$ and runs the generator in \file{lift9/}. It decodes $99\,574$ maps from \file{lift9/maps9.bin}. The verifier checks each map and the union of admissible sizes for each of the $835$ retained representatives.

Each source set has at least $20$ points and hence spans the ambient affine space, since $s(8)\le18$. Scanning the points in generation order, we take the first point and then each point outside the affine span of those already chosen. The images of these ten points determine the map. Ten bits encode the zero-based index of the representative in the retained list. Five bits encode the position of each image in its point list. Thus one map fits in eight bytes, with four bits unused. The replay reconstructs the map and checks invertibility and the image of the entire source set.

\smallskip
\noindent\complabel{gen10}{C4}\textbf{\comp{gen10}. Dimension ten.}
Programs in \file{staged/} and \file{top/} supply and check the lists in Table~\ref{tab:c4}. The affine maps send the $74$ rows for $(32,20)$ and $(32,21)$ to four representatives and the $200$ rows of size $33$ to seven representatives.

Of the thirteen catalogs at sizes $31$ and $32$, the archive contains twelve in full. For $(31,22)$, \file{staged/a31_from22.sha256} gives a row count and a SHA-256 digest for each of the $124$ nine-dimensional representatives $R$. The replay generates all $411\,288$ rows and checks both quantities for each $R$. The digest covers the record for $R$ (including its mask) followed by its rows in lexicographic byte order, with multiplicities. The four-coset check uses the rows themselves. In full mode the replay regenerates the other twelve catalogs and compares each with its stored counterpart as a multiset of normalized rows. The comparisons test reproducibility. Exhaustive generation establishes completeness.

The two four-coset catalogs retain their rows over the same nine-dimensional representative, as required by Lemma~\ref{lem:coverage}. The staged generator can reject the first point $x$ after the anchor $\{0,\eta\}$ when $\ell(x+\eta)<\ell(x)$, since the translation by $\eta$ would order that point before $x$.

\subsection{Final extension searches and examples}

\noindent\complabel{single}{C5}\textbf{\comp{single}. Single-coset exclusions.}
The program \file{research/replay_native.py} runs the search implemented in \file{last/final_search.cpp} on the $326$ inputs in Table~\ref{tab:c4}. The search-tree certificates cover $326-4+74=396$ inputs. For $(32,20)$ and $(32,21)$ they include all $74$ generated extensions, among them the four representatives used in the geometric search. The program \file{research/tree/produce.cpp} generates the search trees locally.

The independent checker \file{research/tree/check.cpp} reconstructs each anchor and its candidates, follows both branches at each decision and verifies the bound that closes each branch. Where the certificate calls for a coloring, the checker reconstructs a proper coloring of the remaining graph. The counts in \file{research/tree/certified_rows.tsv} total $25\,895\,181$ checked nodes. The file \file{research/tree/manifest.tsv} records the digest of each certificate stream.

\smallskip
\noindent\complabel{cosets}{C6}\textbf{\comp{cosets}. Four-coset exclusions.}
The program \file{research/paper/artifact/check_pairs.cpp} enumerates the eligible pairs and checks the candidate sets and matchings of Proposition~\ref{prop:fourterminal}. At $(31,22)$ a separate run with \texttt{--enumerate} tests all $89$ nine-element subsets of the eight surviving candidate sets directly. A second check enumerates triangles of compatible nine-point blocks and verifies that the fourfold sumset fills $V_9$ for every triangle. At $(32,23)$ the program \file{research/paper/artifact/check_b23.py} also verifies that both candidate sets are empty.

\smallskip
\noindent\complabel{cliques}{C7}\textbf{\comp{cliques}. Size-$33$ and size-$34$ exclusions.}
The small graph checker \file{research/paper/artifact/check_large_sections.py} uses the eight sets printed in Appendix~\ref{app:large-reps}. The size-$34$ input is obtained from the published matrix by \file{top/bv34.py}. The checker confirms that it is a $34$-point Sidon set in $V_{10}$, which suffices by Proposition~\ref{prop:bv34}. Appendix~\ref{app:large-reps} records the projection and column weights.

\smallskip
\noindent\complabel{examples}{C8}\textbf{\comp{examples}. Attainment examples.}
The program \file{research/paper/artifact/check_examples.py} checks the coordinates of the $48$-point set in Appendix~\ref{app:witness}, the derivative counts of the APN example, and its displayed Walsh coefficient.

\subsection{Independent checks of the enumeration}

For dimension seven, Lemma~\ref{lem:span7} allows us to fix an affine basis. An independent enumeration produced $34\,160$ sets. The program \file{reduction8/check7.py} identifies their affine classes from the membership patterns of the basis vertices in the odd-subset representations of the extra points~\cite{venn}.

In dimensions eight and nine, a separate generator adds points in increasing order and normalizes translations only after completing a block. For the same lower representatives and the same size and Walsh restrictions, it reproduced the multisets of normalized extensions. A separate canonical-form program compared the affine relation codes up to coordinate permutation, confirming that the representatives in each dimension are pairwise inequivalent.

In dimension nine this comparison covered a larger family. The instructions in \file{research/classification/classification.md} require the earlier file \file{lift9/maps9.txt}. The compact replay uses \file{lift9/maps9.bin} for the cases in \comp{gen9}.

An orbit--stabilizer count checks the number of marked extensions above each listed representative~\cite[Chapter~10]{kaski-ostergard}. A representative missing entirely from the list would escape this check. Fix a representative $S$ in dimension $d$ and a lower representative $A_0$ in dimension $d-1$. Fix the size restrictions and the filter on the marked extensions. The count of translation-normalized marked rows with upper set equivalent to $S$ and lower set exactly $A_0$ is
\[
 \frac{|\operatorname{Aut}(A_0)|}{|\operatorname{Aut}(S)|}
 \sum_{\Pi} |\operatorname{Stab}_{\mathrm{tr},\Pi}(S\setminus\Pi)|.
\]
Here the sum runs over affine hyperplanes $\Pi$ of the ambient space for which $S\cap\Pi$ is largest, is affinely equivalent to $A_0$, and satisfies the stated restrictions with $S$. The groups $\operatorname{Aut}$ are ambient affine stabilizers. The group $\operatorname{Stab}_{\mathrm{tr},\Pi}$ uses translations parallel to $\Pi$. Each allowed $\Pi$ gives $|\operatorname{Aut}(A_0)|$ affine maps to the standard hyperplane, each with $2^{d-1}$ ambient extensions. Dividing first by $|\operatorname{Aut}(S)|$ counts the marked copies. Dividing each copy's contribution by its translation orbit size gives the displayed formula. A discrepancy would flag a missing or extra normalized row in that representative's fiber, or an error in the orbit count. Agreement checks the listed representatives. Completeness of the families comes from exhaustive generation.

For the large dimension-ten catalogs, a separate generator splits the opposite block by a character of maximum Walsh magnitude and imposes the pair-sum and parity conditions on the halves. The six character-split comparisons cover $420\,978$ rows in Table~\ref{tab:c4}: $(31,21)$, $(31,22)$ and the four cases with $h=32$. The full native replay checks $421\,002$ rows across thirteen catalogs, adding the $24$ direct rows for $(31,20)$.

\subsection{Checking the exclusions by Boolean satisfiability}\label{sec:clausal}

\noindent\complabel{sat}{C9}\textbf{\comp{sat}. Clausal certificates.}
There is a second way to exclude the extensions in \comp{cosets} and \comp{cliques}. For each input we construct a Boolean formula in conjunctive normal form (CNF) that would be satisfiable if the extension existed. Regenerating the formula from the point data and comparing it byte for byte with the archived CNF checks which formula was used. A proof in LRAT format certifies that this formula is unsatisfiable. CaDiCaL produced the proofs, which were checked by LRAT-TRIM and by a separate reverse-unit-propagation checker~\cite{drat,lrat,lrat-trim}.

The geometric reduction is essential to interpreting these certificates. For some inputs the geometric tests already exclude every choice. In those cases the encoder produces a formula containing the empty clause, which makes the formula immediately unsatisfiable. This occurs for $747$ of the $1\,148$ inputs. We describe these cases along with the general encodings.

\begin{description}
\item[Four cosets, $(31,22)$.]
Using the block lists from \comp{gen10}, \file{research/sat/assembly.cpp} rebuilds the graph of compatible nine-point blocks over each $R$. For each edge, it intersects the lists of forward neighbors of the endpoints. This enumerates each triangle once. A completion gives such a triangle. A shear fixes the translations of two blocks, leaving one relative translation in $V_9$. The formula requires at least one triangle to be selected. For each triangle and each shift attained by its fourfold sumset, a clause forbids the nine bits of the shift when that triangle is selected. Nine of the $124$ graphs have no triangle, so the clause requiring a selection is empty.

\item[Four cosets, $(32,23)$.]
Here the same program enumerates compatible pairs and requires at least one pair to be selected. The last block would need eight points outside the threefold sumset. Six of the eight representatives have no compatible pair. Each of the other two has just one pair, with no possible point for the last block. Its formula therefore both requires and forbids selection of that pair.

\item[Anchored extensions, $h=33,34$.]
The program \file{research/sat/extension.cpp} considers $889$ anchors at size $33$ and $127$ at size $34$. At the two sizes, respectively, $617$ and $87$ anchors are forbidden, and a further $26$ and $2$ leave fewer than $49-h-2$ color classes. Each of these cases gives the empty clause.

For the remaining anchors, point variables select candidates compatible with the fixed pair. Selecting both endpoints of a pair forces its pair variable to be true. At most one pair variable for a given sum may be true. Each color class contains at most one selected point, so a completion must occupy at least $49-h-2$ classes. A sequential counter imposes this lower bound~\cite{sinz}. As in Proposition~\ref{prop:large}, we drop the largest-section condition. Unsatisfiability excludes a Sidon extension. The stronger bound on the clique number comes from the graph computation in \comp{cliques}.
\end{description}

Thus the four-coset encoding enumerates compatible blocks independently of the pair search in \comp{cosets}. Both routes rely on completeness of the lists in \comp{gen8}--\comp{gen10}. The LRAT check starts only after the geometric tests and the enumeration of pairs or triangles have been translated into clauses.

\subsection{Controls}

For the positive control the target was changed to $48$ points. The resulting $(32,20)$ branch produced two extensions, both affinely equivalent to Chen's set in Appendix~\ref{app:witness}. For negative controls the pair checker rejected deliberately malformed matching or catalog inputs, as recorded in \file{research/paper/artifact/pair_validation.log}. The tree checker also rejected malformed streams in the checks recorded in \file{research/tree/negative_controls.log}.

\subsection{Reproducing the computations}

Extract \file{proof-replay-compact.zip} into a fresh, writable directory. Run the commands below from the extraction root. See \file{README.md} for the programs used in \comp{linear}--\comp{sat} and \file{REPRODUCE.md} for file formats and detailed instructions.

Use Python 3.11 or later with assertions enabled and an x86-64 C++20 compiler supporting unsigned 128-bit integers. On Windows, use Clang with x64 MinGW-w64 headers and libraries. To run the full geometric replay with four parallel jobs, use
\begin{verbatim}
python research/replay_windows.py --jobs 4
\end{verbatim}
On Linux, use GCC or Clang and run
\begin{verbatim}
JOBS=4 bash replay.sh full
\end{verbatim}

Both launchers verify the $204$ file digests in \file{SHA256SUMS} and invoke \file{research/replay_native.py}. Each run needs a fresh work directory. Both modes regenerate the $(31,22)$ catalog and place a checked copy in \file{staged/a31_from22.catalog} before the four-coset check. Only the full replay regenerates the other twelve catalogs (Table~\ref{tab:replay-modes}). This last step follows the geometric exclusions. The message \texttt{native verify} marks the end of the first stage. Wait for the launcher to report completion of the full run.

\begin{table}[htbp]
\centering\small
\caption{How the two replay modes handle the $421\,002$ rows at sizes $31$ and $32$.}\label{tab:replay-modes}
\begin{tabular}{@{}lrrll@{}}
\toprule
Cases & Catalogs & Rows & \texttt{verify} & \texttt{full} \\
\midrule
$(31,22)$ & 1 & $411\,288$ & Regenerate and check & Regenerate and check \\
Other cases & 12 & $9\,714$ & Use stored rows & Regenerate and compare \\
\bottomrule
\end{tabular}
\end{table}

An earlier full replay of the compact package took about $36$ minutes on Windows with four parallel jobs, Python 3.14.3 and Clang 22.1.8. It used the scalar generator for all thirteen catalogs. Some independent certificate checks ran concurrently.

\paragraph{Additional checks.}
To check the examples in \comp{examples} separately, run
\begin{verbatim}
python research/paper/artifact/check_examples.py
\end{verbatim}
Use \texttt{python3} on Linux. For the independent check in \comp{single}, use \file{research/tree/replay.py} with the producer and checker as described in \file{REPRODUCE.md}.

For \comp{sat}, the default run of \file{research/paper/artifact/check_cnf_binding.py} compares the eight regenerated formulas for $(32,23)$ byte for byte with the supplied CNFs. To compare all $1\,148$ formulas, first complete the geometric replay. Copy the three optional archives listed in Table~\ref{tab:archives} to \file{research/sat/} and use the command with \texttt{--scope all} in \file{REPRODUCE.md}. This selects $124$ formulas for $(31,22)$, eight for $(32,23)$, $889$ for $h=33$ and $127$ for $h=34$. It skips the $846$ formulas for $h=30$ in the assembly archive. Checking the LRAT proofs is a separate step described in \file{research/sat/README.md}.

\section*{Data availability}

The ancillary file \file{proof-replay-compact.zip} contains all programs and data needed for the full geometric replay, the search-tree producer and checker, and the eight CNF/LRAT pairs for $(32,23)$. Only the additional clausal checks in \comp{sat} require the three optional archives in Table~\ref{tab:archives}.

The ancillary file \file{archives.sha256} gives the four archive digests in machine-readable form. Inside the compact ZIP, \file{SHA256SUMS} lists the digests of the $204$ files. To check a rebuild with \file{research/paper/artifact/build.py}, compare the internal manifests. Different compression libraries can produce different ZIP files from identical contents.

\begin{table}[H]
\centering\small
\caption{Replay and certificate archives. The optional entries follow \texttt{REPRODUCE.md}.}\label{tab:archives}
\begin{tabular*}{.91\linewidth}{@{\extracolsep{\fill}}lr@{}}
\toprule
Filename and SHA-256 digest & Bytes\\
\midrule
\multicolumn{2}{@{}l@{}}{\textit{Main replay package}}\\[2pt]
\file{proof-replay-compact.zip} & $1\,387\,532$\\[-1pt]
\multicolumn{2}{@{}l@{}}{\footnotesize\ttfamily f4d3652ba88c7f669ac3c37fba41aebb16cffed4bd5d58284fd0ed8dcd3492de}\\
\midrule
\multicolumn{2}{@{}l@{}}{\textit{Optional clausal certificates for \comp{sat}}}\\[2pt]
\file{assembly_certificates.zip} & $24\,149\,095$\\[-1pt]
\multicolumn{2}{@{}l@{}}{\footnotesize\ttfamily 6a12b2acecb7ba713df7b96b52a725af47e02199b0609fd0e6ff8b73a56297fe}\\
\addlinespace[4pt]
\file{h33_certificates.zip} & $259\,529\,004$\\[-1pt]
\multicolumn{2}{@{}l@{}}{\footnotesize\ttfamily 392ab94d747ba7ffb0856bd88606273536fd0e6ccfddf607881b22cc82f91da7}\\
\addlinespace[4pt]
\file{bv34_certificates.zip} & $20\,549\,175$\\[-1pt]
\multicolumn{2}{@{}l@{}}{\footnotesize\ttfamily f301a60ac577e7ee596af17c1c802370abe438dd1e1ed444482a52369e1098fb}\\
\bottomrule
\end{tabular*}
\end{table}

\appendix

\section{Eight-dimensional covering representatives}\label{app:reps8}

Each line gives an index, a cardinality, and the complete point list in the binary integer coordinates of Section~\ref{sec:prelim}. The indices are those of the representatives $A_i$ in Section~\ref{sec:catalogs}.

\begin{verbatim}
Index  Size  Points
  1    13   0 1 2 4 8 16 32 64 15 62 99 128 147
  2    14   0 1 2 4 8 16 32 64 15 62 99 128 147 198
  3    13   0 1 2 4 8 16 32 64 15 62 99 128 149
  4    14   0 1 2 4 8 16 32 64 15 62 99 128 149 198
  5    13   0 1 2 4 8 16 32 64 15 62 99 128 150
  6    15   0 1 2 4 8 16 32 64 15 62 99 128 169 210 247
  7    13   0 1 2 4 8 16 32 64 15 62 99 128 212
  8    13   0 1 2 4 8 16 32 64 15 62 99 87 128
  9    14   0 1 2 4 8 16 32 64 15 62 99 87 128 147
 10    15   0 1 2 4 8 16 32 64 15 62 99 87 128 147 166
 11    16   0 1 2 4 8 16 32 64 15 62 99 87 128 147 166 201
 12    17   0 1 2 4 8 16 32 64 15 62 99 87 128 147 166 217 234
 13    15   0 1 2 4 8 16 32 64 15 62 99 87 128 147 170
 14    16   0 1 2 4 8 16 32 64 15 62 99 87 128 147 181 201
 15    14   0 1 2 4 8 16 32 64 15 62 99 87 128 149
 16    15   0 1 2 4 8 16 32 64 15 62 99 87 128 149 166
 17    16   0 1 2 4 8 16 32 64 15 62 99 87 128 149 166 201
 18    18   0 1 2 4 8 16 32 64 15 62 99 87 128 149 178 206 232 251
 19    15   0 1 2 4 8 16 32 64 15 62 99 87 128 149 239
 20    14   0 1 2 4 8 16 32 64 15 62 99 87 128 250
\end{verbatim}

\section{Coordinates of a 48-point set}\label{app:witness}

The coordinates below give a Sidon set obtained from Chen's binary linear $[47,36,5]$ code~\cite{chen,grassl}.
\[
\begin{array}{rrrrrrrr}
 0&1&2&4&8&16&32&54\\
 64&121&128&151&171&256&341&390\\
 421&504&512&596&686&688&743&744\\
 787&826&911&972&985&994&1024&1075\\
 1135&1353&1366&1388&1420&1491&1548&1574\\
 1597&1656&1738&1778&1822&1872&1938&2029
\end{array}
\]
The $\binom{48}{2}=1\,128$ pair sums are distinct. Its maximum nontrivial Walsh magnitude is $16$. Each of its three largest hyperplane sections has size $32$, and each has a largest $9$-section of size $20$. These claims can be checked by listing the pair sums and, for each nonzero linear functional $u$, counting the points in the two fibers of $u$. Thus the example realizes the pair $(h,b)=(32,20)$ for a $48$-point target.

\section{The Farkas certificate for \texorpdfstring{$(h,b)=(30,20)$}{(h,b)=(30,20)}}\label{app:farkas}

To specify the row indices in Tables~\ref{tab:farkas-equalities} and~\ref{tab:farkas}, number the inequalities starting at zero. First take the counting equality~\eqref{eq:lp-count}, then the individual moments~\eqref{eq:lp-moments} in lexicographic order on $(i,j)$, then the mixed moments~\eqref{eq:lp-mixed} in lexicographic order on $(i,\ell)$, and finally the product equality~\eqref{eq:lp-product}. For each equality $a\cdot x=b$ list $a\cdot x\le b$ followed by $-a\cdot x\le-b$.

The remaining rows are~\eqref{eq:split} in the form $-\sum_v F_{\boldsymbol k}(v)x_v\le F_{\boldsymbol k}(\boldsymbol n)$. List the all-even splits first and the all-odd splits second. Within each parity, use increasing lexicographic order on $\boldsymbol k$, with $0\le k_i\le n_i$ and $\sum_i k_i\ge6$. Row $32$ is the split $(0,0,0,6)$, and row $3245$ is $(19,9,9,9)$.

All rows omitted from the tables have multiplier zero. For each of the $188$ patterns in Section~\ref{sec:lp}, compute the weighted sum of its coefficients using these rows. The minimum is zero, attained on $98$ patterns, and the maximum is $1\,362\,394\,693\,632$. Applying the same multipliers to the right-hand sides gives $-20\,296\,410\,255\,360$. See \comp{linear} for the companion data and checker.

\begin{table}[htbp]
\centering\small
\caption{Nonzero Farkas multipliers for the equality rows.}\label{tab:farkas-equalities}
\begin{tabular}{@{}rr@{\qquad}rr@{\qquad}rr@{}}
\toprule
Row & Multiplier & Row & Multiplier & Row & Multiplier\\
\midrule
1 & 199304413887 & 13 & 599939070 & 25 & 3548987430\\
2 & 37509272824 & 14 & 53347602018 & 27 & 3590851434\\
5 & 415175068 & 17 & 617485707 & 29 & 3590851434\\
6 & 52379969190 & 19 & 2938228920 & 31 & 13004095968\\
9 & 599939070 & 21 & 2938228920 &  & \\
10 & 52379969190 & 23 & 2957857464 &  & \\
\bottomrule
\end{tabular}
\end{table}

\begin{table}[htbp]
\centering\small
\caption{Nonzero Farkas multipliers for the split-weight rows.}\label{tab:farkas}
\begin{tabular}{@{}rrr@{\qquad}rrr@{}}
\toprule
Row & Split weight $\boldsymbol k$ & Multiplier &
Row & Split weight $\boldsymbol k$ & Multiplier\\
\midrule
33 & $(0,0,0,8)$ & 41991672 & 1826 & $(20,0,2,8)$ & 88941840\\
50 & $(0,0,8,8)$ & 156319032 & 1827 & $(20,0,4,0)$ & 1338459696\\
52 & $(0,0,10,2)$ & 770408880 & 1832 & $(20,0,6,0)$ & 2887500240\\
53 & $(0,0,10,4)$ & 1566366036 & 1838 & $(20,0,8,2)$ & 98756112\\
54 & $(0,0,10,6)$ & 326989296 & 1843 & $(20,0,10,2)$ & 11464365132\\
55 & $(0,0,10,8)$ & 11323648764 & 1844 & $(20,0,10,4)$ & 272491080\\
82 & $(0,2,10,8)$ & 98756112 & 1845 & $(20,0,10,6)$ & 1316653236\\
107 & $(0,4,10,0)$ & 1131451164 & 1846 & $(20,0,10,8)$ & 325481496\\
146 & $(0,8,0,8)$ & 156319032 & 1847 & $(20,2,0,0)$ & 2292236112\\
162 & $(0,8,8,0)$ & 18305832 & 1851 & $(20,2,0,8)$ & 88941840\\
167 & $(0,8,10,0)$ & 10957370964 & 1872 & $(20,2,10,0)$ & 10713459708\\
168 & $(0,8,10,2)$ & 88941840 & 1873 & $(20,2,10,2)$ & 156319032\\
173 & $(0,10,0,2)$ & 52990416 & 1877 & $(20,4,0,0)$ & 1338459696\\
174 & $(0,10,0,4)$ & 1044162156 & 1907 & $(20,6,0,0)$ & 2887500240\\
176 & $(0,10,0,8)$ & 11191874052 & 1932 & $(20,6,10,0)$ & 1571647860\\
177 & $(0,10,2,0)$ & 608422032 & 1938 & $(20,8,0,2)$ & 98756112\\
181 & $(0,10,2,8)$ & 98756112 & 1962 & $(20,8,10,0)$ & 890207664\\
182 & $(0,10,4,0)$ & 1435662180 & 1966 & $(20,8,10,8)$ & 14363405736\\
192 & $(0,10,8,0)$ & 10653159948 & 1968 & $(20,10,0,2)$ & 11051157684\\
193 & $(0,10,8,2)$ & 88941840 & 1969 & $(20,10,0,4)$ & 54498216\\
199 & $(0,10,10,4)$ & 2889059400 & 1970 & $(20,10,0,6)$ & 1293874956\\
200 & $(0,10,10,6)$ & 1194363936 & 1971 & $(20,10,0,8)$ & 497917800\\
201 & $(0,10,10,8)$ & 2338010856 & 1972 & $(20,10,2,0)$ & 11017670724\\
552 & $(4,10,10,0)$ & 711882912 & 1973 & $(20,10,2,2)$ & 156319032\\
1482 & $(16,0,10,0)$ & 692254368 & 1982 & $(20,10,6,0)$ & 1267436844\\
1607 & $(16,10,0,0)$ & 692254368 & 1987 & $(20,10,8,0)$ & 281785632\\
1637 & $(18,0,0,0)$ & 1438488864 & 1991 & $(20,10,8,8)$ & 14363405736\\
1816 & $(18,10,10,8)$ & 11831429856 & 1993 & $(20,10,10,2)$ & 41991672\\
1818 & $(20,0,0,2)$ & 2338010856 & 1995 & $(20,10,10,6)$ & 14819656968\\
1819 & $(20,0,0,4)$ & 1194363936 & 1996 & $(20,10,10,8)$ & 212061836928\\
1820 & $(20,0,0,6)$ & 2889059400 & 3245 & $(19,9,9,9)$ & 13004095968\\
1822 & $(20,0,2,0)$ & 2292236112 &  &  & \\
\bottomrule
\end{tabular}
\end{table}

\section{Coordinates for the four-coset matching certificates}\label{app:matching-data}

For each row of Table~\ref{tab:pool}, we list the nine-dimensional representative $R_j$, the blocks $Q_1,Q_2$, and the candidate set $P=V_9\setminus(R_j+Q_1+Q_2)$. The index $j$ uses the retained-row order of Section~\ref{sec:catalogs}. In the original representative file, bit $i$ of the first field records $h=30+i$. The paper retains rows with at least one of bits $1,2,3$ set. The replay's matching index gives the corresponding original row and group number.

All eight representatives contain the common subset
\[
 J_0=\{0,1,2,4,8,15,16,32,62,64,87,99,128,147,256\}.
\]
Thus $R_j\setminus J_0$ determines $R_j$.

\paragraph{Representative $R_{368}$.}
\[
\begin{aligned}
R_{368}\setminus J_0&=\{166,201,277,295,350,428,458\},\\
Q_1&=\{0,22,77,100,212,249,411,495,501\},\\
Q_2&=\{0,42,149,228,274,376,408,421,477\},\\
P&=\{5,24,57,138,156,184,186,263,291,322,496\}.
\end{aligned}
\]

\paragraph{Representative $R_{415}$.}
\[
\begin{aligned}
R_{415}\setminus J_0&=\{166,201,277,300,441,479,498\},\\
Q_1&=\{0,25,77,100,168,380,412,430,448\},\\
Q_2&=\{0,28,69,118,171,303,413,488,501\},\\
P&=\{45,106,151,190,262,280,283,327,357\}.
\end{aligned}
\]

\paragraph{Representative $R_{427}$.}
\[
\begin{aligned}
R_{427}\setminus J_0&=\{166,201,277,301,383,455,501\},\\
Q_1&=\{0,26,70,253,330,369,404,423,478\},\\
Q_2&=\{0,41,76,153,194,304,385,426,499\},\\
P&=\{98,175,209,227,281,300,303,448,506\}.
\end{aligned}
\]

\paragraph{Representative $R_{440}$.}
\[
\begin{aligned}
R_{440}\setminus J_0&=\{166,217,234,277,295,347,395\},\\
Q_1&=\{0,26,75,114,228,372,392,453,494\},\\
Q_2&=\{0,55,90,148,251,325,391,442,450\},\\
P&=\{110,167,189,253,269,293,329,360,403,428\}.
\end{aligned}
\]

\paragraph{Representative $R_{442}$.}
\[
\begin{aligned}
R_{442}\setminus J_0&=\{166,217,234,277,295,347,480\},\\
Q_1&=\{0,22,43,181,233,301,375,443,479\},\\
Q_2&=\{0,29,37,84,154,361,388,424,502\},\\
P&=\{7,81,110,192,198,231,350,397,421\}.
\end{aligned}
\]

\paragraph{Representative $R_{448}$.}
\[
\begin{aligned}
R_{448}\setminus J_0&=\{166,217,234,277,295,395,474\},\\
Q_1&=\{0,22,100,208,354,376,401,426,500\},\\
Q_2&=\{0,27,111,251,274,340,407,416,493\},\\
P&=\{167,178,180,206,221,294,315,332,351,444\}.
\end{aligned}
\]

\paragraph{Representative $R_{456}$.}
\[
\begin{aligned}
R_{456}\setminus J_0&=\{166,217,234,277,300,350,466\},\\
Q_1&=\{0,26,39,159,233,336,354,431,475\},\\
Q_2&=\{0,28,78,218,225,298,369,401,491\},\\
P&=\{61,142,313,317,418,457,503,506,511\}.
\end{aligned}
\]

\paragraph{Representative $R_{824}$.}
\[
\begin{aligned}
R_{824}\setminus J_0&=\{181,201,278,299,347,487,506\},\\
Q_1&=\{0,27,163,191,313,371,399,465,502\},\\
Q_2&=\{0,44,202,249,285,337,358,393,443\},\\
P&=\{33,49,114,124,133,170,338,348,471,488\}.
\end{aligned}
\]

\section{Ten-dimensional representatives for sizes 33 and 34}\label{app:large-reps}

The sets $U_1,\ldots,U_7$ are the size-$33$ representatives in the order of the stored representative list. The set $U_8$ is the size-$34$ representative of Proposition~\ref{prop:bv34}. All coordinates use the binary integer encoding of Section~\ref{sec:prelim}. These are the eight inputs to the candidate-graph construction in Proposition~\ref{prop:large}.

In the order printed by Bouyukliev and Varbanov~\cite[Theorem~5.4]{bv}, the column weights of $M_{\mathrm{BV}}^{\mathsf T}$ in the parity-check matrix $[M_{\mathrm{BV}}^{\mathsf T}\mid I_{11}]$ are
\[
  (5,5,5,7,5,5,5,5,5,5,7,5,7,5,7,5,5,7,7,5,5,7,5).
\]
The remaining eleven columns have weight one. In the odd-weight hyperplane the last coordinate is determined by the first ten. With the rows numbered from zero in their printed order, the label of projected column $j$ of $M_{\mathrm{BV}}^{\mathsf T}$ is $\sum_{i=0}^{9} 2^i(M_{\mathrm{BV}}^{\mathsf T})_{ij}$. The identity block contributes $\{0\}\cup\{2^i:0\le i\le9\}$. Together these labels give $U_8$ below.

\begin{verbatim}
Set  Size Points
U1   33   0 1 2 4 8 16 32 64 15 62 99 128
          169 210 247 256 275 294 329 419 479 512 533
          556 595 670 756 872 882 921 942 966 1003
U2   33   0 1 2 4 8 16 32 64 15 62 99 87
          128 147 166 201 256 277 295 347 442 463 512
          553 593 684 733 746 771 827 841 930 982
U3   33   0 1 2 4 8 16 32 64 15 62 99 87
          128 147 166 201 256 277 295 347 442 463 512
          553 593 684 733 746 771 827 841 930 1020
U4   33   0 1 2 4 8 16 32 64 15 62 99 87
          128 147 166 201 256 277 295 347 442 463 512
          553 593 684 733 746 771 827 841 982 1020
U5   33   0 1 2 4 8 16 32 64 15 62 99 87
          128 147 166 201 256 277 295 350 442 455 512
          534 557 695 706 750 814 843 923 989 1014
U6   33   0 1 2 4 8 16 32 64 15 62 99 87
          128 147 166 201 256 277 295 350 442 511 512
          538 582 660 675 762 780 872 884 984 1009
U7   33   0 1 2 4 8 16 32 64 15 62 99 87
          128 147 181 201 256 278 299 366 460 469 512
          539 586 621 662 700 823 849 955 971 999
U8   34   0 1 2 4 8 16 32 64 89 122 128 155
          170 207 244 256 267 301 326 348 355 474 512
          542 556 587 627 669 690 822 906 931 932 973
\end{verbatim}

\end{document}